\documentclass[11pt,a4paper]{article}
\usepackage[T1]{fontenc}
\usepackage[utf8]{inputenc}
\usepackage{lmodern,amsmath,amssymb,amsthm,mathtools,booktabs,array,longtable}
\usepackage[hmargin=20mm,vmargin=20mm]{geometry}
\usepackage{microtype}
\newcommand{\rk}{\operatorname{rank}}
\newcommand{\cyc}{\mathop{\sum}\nolimits_{\rm cyc}}
\newcommand{\B}{\mathcal B}
\newcommand{\Span}[1]{\langle #1\rangle}
\newcommand{\diag}{\operatorname{diag}}
\newcommand{\Alt}{\operatorname{Alt}}

\AtBeginDocument{\setlength{\abovedisplayskip}{6pt plus 2pt minus 2pt}
\setlength{\belowdisplayskip}{6pt plus 2pt minus 2pt}
\setlength{\jot}{2pt}}
\usepackage[hidelinks]{hyperref}
\hypersetup{pdfauthor={Tarik A\"it Aissa, Said El Bourkadi, Mohammed Wadia Mansouri},pdftitle={Locally Conformal Born Lie Algebras: Existence, Lagrangian Extensions and Classification},pdfsubject={Locally conformally symplectic Lie algebras and Born geometry}}
\allowdisplaybreaks[2]
\newtheorem{mainresult}{Theorem}

\newtheorem{theorem}{Theorem}[section]
\newtheorem{proposition}[theorem]{Proposition}
\newtheorem{lemma}[theorem]{Lemma}
\newtheorem{corollary}[theorem]{Corollary}
\theoremstyle{definition}
\newtheorem{definition}[theorem]{Definition}
\newtheorem{example}[theorem]{Example}
\theoremstyle{remark}
\newtheorem{remark}[theorem]{Remark}
\newcommand{\fg}{\mathfrak g}
\newcommand{\fh}{\mathfrak h}
\newcommand{\fa}{\mathfrak a}
\newcommand{\jideal}{\mathfrak j}
\newcommand{\fs}{\mathfrak s}
\newcommand{\fk}{\mathfrak k}
\newcommand{\R}{\mathbb R}
\newcommand{\Id}{\operatorname{Id}}
\newcommand{\ad}{\operatorname{ad}}
\newcommand{\tr}{\operatorname{tr}}
\newcommand{\heis}{\mathfrak h}
\newcommand{\spn}{\operatorname{span}}
\newcommand{\End}{\operatorname{End}}
\newcommand{\Lie}{\mathcal L}
\newcommand{\sgn}{\operatorname{sign}}
\newcommand{\cod}{\mathcal K}
\title{Locally Conformal Born Lie Algebras:\\ Existence, Lagrangian Extensions and Classification}
\author{%
  Tarik A\"it Aissa\thanks{\href{mailto:tarik.aitaissa@uit.ac.ma}{\texttt{tarik.aitaissa@uit.ac.ma}}} \quad Said El Bourkadi\thanks{\href{mailto:said.elbourkadi@uit.ac.ma}{\texttt{said.elbourkadi@uit.ac.ma}}} \quad Mohammed Wadia Mansouri\thanks{\href{mailto:mansourimohammed.wadia@uit.ac.ma}{\texttt{mansourimohammed.wadia@uit.ac.ma}}}\\[6pt]
  \small Laboratory of Analysis, Geometry and Applications (LAGA)\\
  \small Department of Mathematics, Faculty of Sciences\\
  \small Ibn Tofail University, Kenitra, Morocco}
\date{}
\begin{document}
\maketitle
\begin{abstract}
Given a locally conformally symplectic Lie algebra $(\fg,\omega,\theta)$, we determine when $\omega$ admits two complementary Lagrangian subalgebras exchanged by a compatible integrable complex structure. We express this condition through two flat affine products satisfying conformal Codazzi identities. For a prescribed ideal polarization we obtain two independent obstructions and compute the kernel of the comparison map to ordinary extension cohomology. For $\theta\ne0$, a definite lift on a nilpotent algebra exists precisely on a Heisenberg algebra times a line. Among six-dimensional nilpotent algebras exactly one further type occurs, with signatures $(4,2)$ and $(2,4)$. In dimension four we distinguish positive and negative definite lifts from neutral lifts for every prescribed LCS pair with nonzero Lee form. For Heisenberg extensions the tests involve a Pfaffian and linear conditions on the coefficients. We also describe the ordered orbits on $\R\oplus\mathfrak{sl}(2,\R)$. Finally we construct a conformal Born connection and prove that vanishing ordinary torsion forces flatness in every signature.
\end{abstract}

\section{Introduction}
Let $(\fg,\omega,\theta)$ be a real Lie algebra of dimension $2n\ge4$ with a nondegenerate two-form $\omega$ and a closed one-form $\theta$ satisfying $d\omega=\theta\wedge\omega$. We ask the following question.
\begin{quote}
For this particular locally conformally symplectic (LCS) form, can one find complementary Lagrangian Lie subalgebras exchanged by an integrable complex structure $J$ preserving $\omega$? Which signatures can the metric $H=\omega(\cdot,J\cdot)$ have?
\end{quote}
Writing $P$ for the involution with these subalgebras as its $+1$ and $-1$ eigenspaces, we call $(P,J)$ an \emph{integrable locally conformal Born lift}. The two summands are isometric and orthogonal for $H$, so the possible signatures are $(2p,2q)$ with $p+q=n$.

The dependence on the form is already visible on $\operatorname{aff}(\mathbb C)$. In the dual basis of \eqref{eq:affform}, fix
\[
 \theta=-2\tau_1,\qquad \omega_\pm=\pm\tau_1\wedge\tau_2+\xi_1\wedge\xi_2.
\]
Both forms satisfy the LCS equation. Yet $\omega_-$ admits a definite lift and $\omega_+$ admits no integrable lift of any signature (Theorem~\ref{thm:affCfixed}).

\paragraph{Geometric background.}
Born reciprocity and the doubled description of string theory motivated the simultaneous use of a neutral metric, a two-form and a second metric \cite{FLM,Kin,SR}. The para-Hermitian formulation underlies the constructions of flux backgrounds, sigma models, doubled algebroids and branes in \cite{Flux,Sigma,AKSZ,Branes}. Freidel, Rudolph and Svoboda \cite{FRS} characterized a compatible connection by generalized torsion. Hamilton, Kotschick and Pilatus \cite{HKP} formulated Born geometry through K\"unneth structures and recursion operators. We use their integrability perspective and allow indefinite metrics.

The local conformal viewpoint goes back to the theory of LCS manifolds \cite{Vaisman}. The stability problem and its relation to contact geometry are developed in \cite{Moser,Pairs,BM}. Examples with nonzero twisted class \cite{Banyaga} and the cohomologies studied in \cite{LV,AOT} explain why the differential $d-\theta\wedge$ is natural here. For invariant structures we draw on \cite{ABP,AO,Origlia}. In particular, local rescaling by $e^{-f}$ with $df=\theta$ makes the two-form closed while generally losing left invariance. Thus a classification of invariant symplectic structures alone cannot decide the prescribed LCS problem.

For a prescribed LCS pair, the Lee form enters the Codazzi equations on both factors of the bicross product. When one factor is a prescribed Lagrangian ideal in the Lee kernel, the comparison with Lagrangian extension cohomology \cite{BC} leads to two separate questions. Does the ideal admit a Lagrangian Lie complement? Does the quotient admit a nondegenerate symmetric cocycle of the required signature? The exact sequence in Section~\ref{sec:lag} addresses the first question, while the second reduces to a linear system followed by a signature test.

Gil-Garc\'ia and Pilatus \cite{GP} classified the Lie algebras admitting integrable symplectic Born structures in low dimensions. For a fixed LCS pair with nonzero Lee form, we determine the possible signatures in dimension four and in the six-dimensional nilpotent case (Sections~\ref{sec:nil6}--\ref{sec:four}). Finally, we extend the generalized torsion approach of \cite{FRS,HKP} to conformal Born geometry. Section~\ref{sec:conn} shows that the resulting connection is flat whenever its ordinary torsion vanishes.

\paragraph{Affine description.}
In the symplectic case, Gil-Garc\'ia and Pilatus \cite{GP} describe Born Lie algebras by bicross products. We use the complex-product formalism of Andrada and Salamon \cite{AS} to identify the contribution of the Lee form on each factor.

\begin{mainresult}[Theorems~\ref{thm:mp} and~\ref{thm:affine}]
Integrable locally conformal Born Lie algebras are precisely the matched pairs of two flat torsion-free affine Lie algebras on a common metric vector space $(V,k)$ for which the two characters combine to a character of the bicross product and each product $D$, with its character $\nu$, satisfies
\[
 (D_xk)(y,z)-(D_yk)(x,z)=\nu(x)k(y,z)-\nu(y)k(x,z).
\]
Under the identification of the two factors by $J$, the metric is $k\oplus k$.
\end{mainresult}

\paragraph{A prescribed Lagrangian ideal.}
For an LCS cotangent extension as in \cite{ABP}, write $\fh$ for the quotient, $L$ for its affine product, $\lambda$ for its Lee character and $\Omega$ for the extension cocycle. Put $\rho(x)=-L_x^t-\lambda(x)\Id$. Fixing $\fh^*$ as the negative eigenspace of $P$ separates the problem into two independent tests.

\begin{mainresult}[Theorem~\ref{thm:lift} and Proposition~\ref{prop:comparison}]
A lift of signature $(2p,2q)$ with this prescribed eigenspace exists if and only if
\begin{enumerate}
\item $\Omega+d_\rho s=0$ for some symmetric map $s:\fh\to\fh^*$,
\item there is a symmetric form $k$ of signature $(p,q)$ on $\fh$ with $d_\rho k^\flat=0$.
\end{enumerate}
The kernel of the map from Lagrangian to ordinary extension cohomology is naturally isomorphic to
$\ker(d-\lambda\wedge:\Lambda^2\fh^*\to\Lambda^3\fh^*)/\Alt Z^1_\rho(\fh,\fh^*)$.
\end{mainresult}

The first test asks for a Lagrangian Lie complement.
In general a splitting in ordinary extension cohomology can fail this test. Theorem~\ref{thm:sequence} places the comparison in an exact sequence and proves injectivity for a nilpotent quotient with nonzero character. The kernel formula extends the symplectic comparison of Baues and Cort\'es \cite{BC} to a nonzero character.

\paragraph{Contact and symplectic extensions.}
Bazzoni and Marrero \cite[Theorems 5.9 and 5.11]{BM} describe LCS Lie algebras of the first kind by contact derivations and, when the Lee vector is central, by symplectic derivations. Theorem~\ref{thm:contact} gives the integrability equations for a splitting adapted to the contact description. In the central case they reduce to a commutation condition.

\begin{mainresult}[Theorem~\ref{thm:central}]
Let $(\fs,\sigma,P_0,J_0)$ be a symplectic Born Lie algebra and $D_0$ a symplectic derivation. Form the central extension by $-\sigma$ with central generator $z$, then adjoin $t$ acting by $D_0$ on $\fs$ and trivially on $z$. For $\omega=\sigma-t^*\wedge z^*$ and $\theta=t^*$, the extension
\[
 Pt=t,\qquad Pz=-z,\qquad Jt=-z,\qquad Jz=t
\]
of $(P_0,J_0)$ is integrable exactly when the base is integrable and
$[D_0,P_0]=[D_0,J_0]=0$.
\end{mainresult}

This criterion concerns the displayed extension of the operators. A different choice of polarizations may lead to a different test.

\paragraph{Nilpotent Lie algebras.}
For $\theta\ne0$, the extension theorem of Bazzoni and Marrero \cite[Theorems 5.15 and 5.16]{BM} applies to every nilpotent LCS Lie algebra. Their Table~2 lists the six-dimensional candidates. We determine which of them admit a lift, keeping the given LCS pair throughout.

\begin{mainresult}[Theorems~\ref{thm:twostep}, \ref{thm:positive} and~\ref{thm:nil6}]
Let $(\fg,\omega,\theta)$ be nilpotent with $\theta\ne0$. A definite integrable lift exists exactly when $\fg\simeq\R\oplus\heis_{2n-1}$, where $\heis_{2n-1}$ is the Heisenberg algebra. In that case every allowed signature occurs.

In dimension six there is exactly one additional isomorphism type admitting an integrable lift. In a dual basis its only nonzero differentials are
\[
 de^5=e^1\wedge e^2,\qquad de^6=e^1\wedge e^5+e^2\wedge e^3.
\]
For every LCS pair with nonzero Lee form on this algebra, the signatures are exactly $(4,2)$ and $(2,4)$.
\end{mainresult}

The definite obstruction uses the complex structure alone and is closely related to the locally conformally K\"ahler results of Sawai \cite{Sawai} and Ornea and Verbitsky \cite{OV}. The converse constructs both polarizations. For the second algebra, we give explicit operators on the compact example of \cite[Theorem 3.9]{BM} in Section~\ref{sec:nil6}.

\paragraph{Dimension four.}
We now allow the LCS pair to vary. The following list answers the resulting existence question on the underlying algebra.

\begin{mainresult}[Theorem~\ref{thm:four}]
A real four-dimensional Lie algebra admits an integrable locally conformal Born structure with $\theta\ne0$ precisely in the following cases.
\begin{enumerate}
\item It is $\R t\ltimes_D\R^3$, where either $\rk D=1$, or $D$ is real diagonalizable with spectrum $(c,r,r)$ counted with multiplicity and $r\ne0$, or some real eigenvalue $c$ satisfies $\dim\ker(D-c\Id)\ge2$ and $\tr D\ne c$.
\item It is $\operatorname{aff}(\R)\oplus\operatorname{aff}(\R)$, $\operatorname{aff}(\mathbb C)$ regarded as real, or $\R\oplus\mathfrak{sl}(2,\R)$.
\item It is an extension of $\heis_3$ by a derivation acting on generators $e,f$ by a nonzero real diagonal matrix or a Jordan block of size two with eigenvalue one, as in \eqref{eq:heisdiag}--\eqref{eq:heisjordan}.
\end{enumerate}
\end{mainresult}

For a prescribed pair, Theorems~\ref{thm:aa4}, \ref{thm:reductive4}, \ref{thm:affCfixed} and~\ref{thm:affRRfixed} determine the signatures in the almost abelian, non-solvable and affine cases. Theorem~\ref{thm:heisfixed} completes the list for the Heisenberg extensions. In particular, for the Jordan block only the neutral signature can occur, whereas a nonzero scalar horizontal action allows every signature. Corollary~\ref{cor:orbits} computes the ordered orbits in the noncompact reductive case.

\paragraph{The conformal Born connection.}
Following the approach to Born geometry in \cite{HKP,FRS}, we distinguish the generalized torsion defined in \eqref{eq:gtors} from ordinary Lie algebra torsion.

\begin{mainresult}[Theorems~\ref{thm:connection} and~\ref{thm:rigid}]
Every algebraic LCB structure admits a unique connection $\B$ with vanishing conformal generalized torsion satisfying
\[
 \B H=\theta\otimes H,\qquad \B\eta=\theta\otimes\eta,\qquad
 \B\omega=\theta\otimes\omega,\qquad \eta=\omega(\cdot,P\cdot).
\]
Its ordinary torsion vanishes if and only if the torsion-free Weyl connection of $(H,\theta)$ preserves $P$ and $J$. In this case $\B$ is flat in every signature.
\end{mainresult}

\section{Algebraic preliminaries and the existence problem}\label{sec:exist}
We first separate the linear problem from the bracket conditions. This distinction lets us prescribe the signature before imposing integrability and gives a common test for the later constructions.

All Lie algebras are real and finite dimensional. Only the ambient LCS algebra is required to satisfy $\dim\fg=2n\geq4$. Our Chevalley--Eilenberg sign convention is $d\alpha(X,Y)=-\alpha([X,Y])$ and
\begin{equation}\label{eq:domega}
d\omega(X,Y,Z)=-\omega([X,Y],Z)+\omega([X,Z],Y)-\omega([Y,Z],X).
\end{equation}
An LCS structure is a nondegenerate $\omega\in\Lambda^2\fg^*$ and a character $\theta$ satisfying $d\omega=\theta\wedge\omega$. The Lee form is unique: if $\beta\wedge\omega=0$, wedging by $\omega^{n-2}$ and using nondegeneracy gives $\beta=0$. We say nonzero-Lee when $\theta\ne0$, retaining $\theta=0$ as the symplectic limit. Exactness of the LCS form means $\omega=d_\theta\alpha$, where $d_\theta=d-\theta\wedge$; it does not mean exactness of the Lee form on a manifold.

\begin{definition}
An algebraic locally conformal Born (LCB) structure on $(\fg,\omega,\theta)$ is a pair $(P,J)$ with
\begin{equation}\label{eq:alg}
P^2=\Id,\quad J^2=-\Id,\quad PJ=-JP,\quad
\omega(PX,PY)=-\omega(X,Y),\quad \omega(JX,JY)=\omega(X,Y).
\end{equation}
Put $H(X,Y)=\omega(X,JY)$, $\eta(X,Y)=\omega(X,PY)$ and $Q=PJ$. It is positive if $H$ is positive definite. It is integrable if $N_P=N_J=0$, where for $A^2=\epsilon\Id$,
\[
N_A(X,Y)=[AX,AY]-A[AX,Y]-A[X,AY]+\epsilon[X,Y].
\]
\end{definition}
The metric $H$ is symmetric and nondegenerate; $\eta$ is symmetric of signature $(n,n)$. Write $U=\fg_+=\ker(P-\Id)$ and $W=\fg_-=\ker(P+\Id)$. They are Lagrangian, $H$-orthogonal and exchanged isometrically by $J$. If $H|_U$ has signature $(p,q)$, $H$ has signature $(2p,2q)$. Indeed, anti-symplecticity makes each eigenspace isotropic and their direct sum forces both dimensions to be $n$. The other claims follow by substituting \eqref{eq:alg}; in particular $H(PX,Y)=H(X,PY)$. The product $Q$ squares to $\Id$. The integrability of $P$ is equivalent to closure of $U,W$ under the bracket, since $N_P(X,Y)=4\pi_{-\epsilon}[X,Y]$ for $X,Y\in\fg_\epsilon$, where $\pi_\epsilon=(\Id+\epsilon P)/2$. If $P,J$ are integrable then $Q$ is integrable, by the complex-product identity \cite{AS}; alternatively, the graphs $x\pm Jx$ are closed by the two components of $N_J(x,y)=0$.

\begin{theorem}\label{thm:fixed}
Every LCS Lie algebra admits algebraic Born structures of every signature $(2p,2q)$, $p+q=n$. For a prescribed LCS pair, the following are equivalent:
\begin{enumerate}
\item There is a compatible integrable Born structure of signature $(2p,2q)$.
\item There are complementary Lagrangian Lie subalgebras $U,W$ and an isomorphism $A:U\to W$ such that $k(x,y)=\omega(x,Ay)$ is symmetric of signature $(p,q)$ and
\begin{align}
[Ax,Ay]&=A\pi_U([Ax,y]+[x,Ay]),\\
A[x,y]&=\pi_W([Ax,y]+[x,Ay]) .\label{eq:graph}
\end{align}
\item There is a compatible integrable complex-product pair $(P,J)$ satisfying \eqref{eq:alg} and the signature condition on $H$.
\end{enumerate}
For a fixed vector-space Lagrangian splitting, all algebraic lifts are parametrized by the nondegenerate symmetric forms $k$ on $U$.
\end{theorem}
\begin{proof}
For a Lagrangian splitting let $I(w)=\omega(\cdot,w)|_U$. Then
\[
 I:W\xrightarrow{\sim}U^*,\quad A=I^{-1}k^\flat,\quad
 P=\diag(1,-1),\quad J=\begin{pmatrix}0&-A^{-1}\\ A&0\end{pmatrix},
 \quad H=k\oplus(A^{-1})^*k .
\]
Conversely $A=J|_U$, $k=H|_U$. For $N_P=0$, $x,y\in U$ and $m=[Ax,y]+[x,Ay]$,
\begin{align*}
 N_J(x,y)&=A^{-1}\pi_W m-[x,y]+[Ax,Ay]-A\pi_U m,\\
 N_J(Jx,y)&=N_J(x,Jy)=-JN_J(x,y).
\end{align*}
Thus $N_J=0\iff \pi_Wm=A[x,y],\ [Ax,Ay]=A\pi_Um$.
\end{proof}
\begin{remark}
This is an existence theorem for \emph{fixed} $(\omega,\theta)$, rather than for an unspecified LCS structure on the underlying algebra. It is not an assertion that the equations always have solutions. In the integrable case $(H,J)$ is locally conformally pseudo-K\"ahler, because $H(JX,Y)=\omega(X,Y)$; in the positive case it is LCK.
\end{remark}

\section{Matched pairs and conformal affine geometry}\label{sec:matched}
Identifying the two polarizations by $J$ turns the mixed bracket into two actions on one vector space. We derive the equations for these actions and relate each to locally conformally Hessian geometry \cite{Osipov}.

Let $V$ carry a nondegenerate symmetric form $k$ and two Lie brackets $[\,,\,]_+$ and $[\,,\,]_-$, with copies $V_+,V_-$. Let $a:V_-\to\End(V_+)$, $b:V_+\to\End(V_-)$ be representations satisfying
\begin{align}
a_u[x,y]_+&=[a_ux,y]_++[x,a_uy]_+-a_{b_xu}y+a_{b_yu}x,\label{eq:mpfirst}\\
b_x[u,v]_-&=[b_xu,v]_-+[u,b_xv]_- -b_{a_ux}v+b_{a_vx}u.\label{eq:mp}
\end{align}
The bicross product bracket is
\begin{equation}\label{eq:bracket}
[(x,u),(y,v)]=([x,y]_++a_uy-a_vx,[u,v]_-+b_xv-b_yu).
\end{equation}
Jacobi on mixed triples is equivalent to the representation and matched-pair identities; conversely complementary Lie subalgebras give precisely this decomposition. Define
\begin{align*}
P(x,u)&=(x,-u),& J(x,u)&=(-u,x),\\
\omega((x,u),(y,v))&=k(x,v)-k(y,u),&\theta(x,u)&=\lambda(x)+\mu(u).
\end{align*}
The metric is $k\oplus k$. Stars denote $k$-adjoints.
\begin{theorem}\label{thm:mp}
The above data give an integrable LCB Lie algebra if and only if
\begin{align}
\lambda([x,y]_+)&=0,&\mu([u,v]_-)&=0,&\lambda(a_ux)&=\mu(b_xu),\label{eq:lee}\\
b_xy-b_yx&=[x,y]_+,&a_uv-a_vu&=[u,v]_-,\label{eq:torsionfree}\\
b_x^*y-b_y^*x&=-[x,y]_+-\lambda(x)y+\lambda(y)x,\label{eq:bcod}\\
a_u^*v-a_v^*u&=-[u,v]_- -\mu(u)v+\mu(v)u.\label{eq:acod}
\end{align}
Every integrable LCB Lie algebra, with its ordered Born data, is obtained in this way.
\end{theorem}
\begin{proof}
With $x,y\in V_+$ and $u,v\in V_-$, \eqref{eq:bracket} gives $N_P=0$ and
\begin{align*}
 -d\theta((x,u),(y,v))&=\lambda([x,y]_++a_uy-a_vx)+\mu([u,v]_-+b_xv-b_yu),\\
 N_J(x,y)&=(b_xy-b_yx-[x,y]_+,\ [x,y]_- -a_xy+a_yx).
\end{align*}
Put $F=d\omega-\theta\wedge\omega$. Then $F|_{\Lambda^3V_\pm}=0$ and
\begin{align*}
 F(x,y,u)&=-k([x,y]_++b_x^*y-b_y^*x+\lambda(x)y-\lambda(y)x,u),\\
 F(x,u,v)&=k(x,[u,v]_-+a_u^*v-a_v^*u+\mu(u)v-\mu(v)u).
\end{align*}
Thus $d\theta=N_J=F=0$ iff \eqref{eq:lee}--\eqref{eq:acod} hold. Conversely take $V=\fg_+$, identify $V_-$ with $JV$, and recover the actions by $[x,Ju]=-a_ux+Jb_xu$.
\end{proof}
\begin{definition}
A conformal Codazzi affine datum $(\fh,D,k,\lambda)$ consists of a flat torsion-free invariant affine product $D$, a nondegenerate symmetric form $k$, and a character $\lambda$, satisfying
\begin{equation}\label{eq:cod}
(D_xk)(y,z)-(D_yk)(x,z)=\lambda(x)k(y,z)-\lambda(y)k(x,z).
\end{equation}
Here $(D_xk)(y,z)=-k(D_xy,z)-k(y,D_xz)$.
\end{definition}
\begin{theorem}\label{thm:affine}
The integrable LCB algebras are exactly the matched pairs of two conformal Codazzi affine data with a common metric space, satisfying the matched-pair compatibility identities \eqref{eq:mpfirst}--\eqref{eq:mp} and the Lee character equations \eqref{eq:lee}. The two affine products are $D_x^+y=b_xy$ and $D_u^-v=a_uv$.
\end{theorem}
\begin{proof}
For $(D,\nu)=(b,\lambda),(a,\mu)$ on the respective factors,
\begin{align*}
 R^D_{xy}&=[D_x,D_y]-D_{[x,y]}=0,\qquad T^D_{xy}=D_xy-D_yx-[x,y]=0,\\
 (D_xk)(y,z)-(D_yk)(x,z)&=-k([x,y]+D_x^*y-D_y^*x,z).
\end{align*}
Hence \eqref{eq:cod} is equivalent to \eqref{eq:bcod} or \eqref{eq:acod}, respectively. Locally $df=\nu$ gives $D(e^{-f}k)\in S^3V^*$, hence $e^{-f}k=D^2\phi$ in affine coordinates.
\end{proof}
\begin{proposition}
Write $b_x=A_x+S_x$, with $A_x^*=-A_x$, $S_x^*=S_x$, and let $\nabla^k$ be the Levi--Civita product of the positive factor. Then \eqref{eq:torsionfree} and \eqref{eq:bcod} on this factor are equivalent to
\begin{align*}
A_xy&=\nabla_x^ky+\tfrac12\{k(x,y)\lambda^\sharp-\lambda(y)x\},\\
S_xy-S_yx&=-\tfrac12\lambda(x)y+\tfrac12\lambda(y)x.
\end{align*}
In particular $k((S_x+\tfrac12\lambda(x)\Id)y,z)$ is totally symmetric. The negative factor has the corresponding formula with $\mu$.
\end{proposition}
\begin{proof}
Writing $\Alt B(x,y)=B_xy-B_yx$, addition and subtraction give
\[
 2\Alt S=-\lambda\wedge\Id,\qquad
 2\Alt(A-\nabla^k)=\lambda\wedge\Id.
\]
The correction $C_xy=(k(x,y)\lambda^\sharp-\lambda(y)x)/2$ satisfies $C_x^*=-C_x$, $2\Alt C=\lambda\wedge\Id$.
For $T(x,y,z)=k((A-\nabla^k-C)_xy,z)$, $T_{ijk}=T_{jik}=-T_{jki}=-T_{kji}=T_{kij}=T_{ikj}=-T_{ijk}$.
\end{proof}
\begin{remark}
The two flat products are not in general the restrictions of the canonical Born connection. For $\lambda=\mu=0$ the equations recover the metric affine version of the symplectic bicross-product description in \cite{GP}.
\end{remark}

\section{Lagrangian ideals, cohomology and Born lifts}\label{sec:lag}
Fixing an ideal as one polarization makes two choices visible. A symmetric section determines the complementary subalgebra, while a nondegenerate symmetric cocycle determines the complex structure. We examine how these choices change under equivalence.

\begin{theorem}\label{thm:ideal}
For any Lagrangian ideal $\jideal$ of an LCS Lie algebra,
\begin{equation}\label{eq:ideal}
[X,Y]=\theta(Y)X-\theta(X)Y\qquad(X,Y\in\jideal).
\end{equation}
It is abelian if $\theta|_{\jideal}=0$, and otherwise is isomorphic to $\R\ltimes_{-\Id}\R^{n-1}$. In the nilpotent case every Lagrangian ideal is abelian and lies in $\ker\theta$.
\end{theorem}
\begin{proof}
For $X,Y\in\jideal$ and $Z\in\fg$,
\[
 -\omega([X,Y],Z)=d\omega(X,Y,Z)=\omega(\theta(X)Y-\theta(Y)X,Z).
\]
If $\theta(u)=1$ on $\jideal$, then $\ad_u|_{\jideal\cap\ker\theta}=-\Id$ on a space of dimension $n-1>0$, excluding nilpotence.
\end{proof}
\subsection{Cotangent extensions and the extension class}
Let $L$ be a flat torsion-free product on $\fh$, $\lambda$ a character and
\begin{equation}\label{eq:rho}
\rho_\lambda(x)=-L_x^t-\lambda(x)\Id
\end{equation}
a representation on $\fh^*$; $t$ here denotes the dual map. For $\Omega\in\Lambda^2\fh^*\otimes\fh^*$ define
\begin{align}
[(x,\alpha),(y,\beta)]&=([x,y],\rho_\lambda(x)\beta-\rho_\lambda(y)\alpha+\Omega(x,y)),\label{eq:extension}\\
\omega((x,\alpha),(y,\beta))&=\beta(x)-\alpha(y),&\theta(x,\alpha)&=\lambda(x).\label{eq:can}
\end{align}
\begin{lemma}\label{lem:extension}
Equations \eqref{eq:extension}--\eqref{eq:can} define an LCS Lie algebra if and only if $d_{\rho_\lambda}\Omega=0$ and
\begin{equation}\label{eq:cyclic}
\Omega(x,y)(z)+\Omega(y,z)(x)+\Omega(z,x)(y)=0.
\end{equation}
Conversely, every LCS algebra with a Lagrangian ideal contained in $\ker\theta$ has such a realization after choosing a Lagrangian complement.
\end{lemma}
\begin{proof}
Write $\rho=\rho_\lambda$ and $\hat x=(x,0)$. The Jacobi sums $\cyc[X,[Y,Z]]$ reduce to
\[
 (d_\rho\Omega)(x,y,z),\qquad ([\rho(x),\rho(y)]-\rho([x,y]))\alpha .
\]
For $F=d\omega-\theta\wedge\omega$ the only possibly nonzero components are
\[
 F(\hat x,\hat y,\hat z)=\cyc\Omega(x,y)(z),\qquad
 F(\hat x,\hat y,\alpha)=\alpha(L_xy-L_yx-[x,y]).
\]
Conversely choose an isotropic section $s$ and identify $u\in\jideal$ with $\omega(s(\cdot),u)$. By Theorem~\ref{thm:ideal}, $[\jideal,\jideal]=0$. Set
\[
 \rho(x)=\ad_{s(x)}|_{\jideal},\quad \Omega(x,y)=[s(x),s(y)]-s([x,y]),\quad
 L_x=-\rho(x)^t-\lambda(x)\Id .
\]
Then $R^L=-(R^\rho)^t=0$ and $F=0$ gives $T^L=0$ and \eqref{eq:cyclic}.
\end{proof}
Define the spaces
\begin{align*}
Z^2_{L,\rho_\lambda}&=\{\Omega\in Z^2_{\rho_\lambda}(\fh,\fh^*):\Omega\text{ satisfies }\eqref{eq:cyclic}\},\\
C_L^1&=\{s\in\operatorname{Hom}(\fh,\fh^*):s(x)(y)=s(y)(x)\},\\
H^2_{L,\rho_\lambda}(\fh,\fh^*)&=Z^2_{L,\rho_\lambda}/d_{\rho_\lambda}C_L^1.
\end{align*}
For $\lambda=0$ this is the extension cohomology of Baues and Cort\'es \cite[Section 5.5 and Theorem 5.13]{BC}. The LCS cotangent equations and the converse for $\jideal\subset\ker\theta$ are due to Angella, Bazzoni and Parton \cite[equations (10)--(11) and Proposition 1.17]{ABP}. We use the marked version to keep the negative polarization fixed while varying the complex structure.
\begin{proposition}\label{prop:marked}
For fixed $(\fh,L,\lambda)$, equivalence classes of extensions preserving the quotient and ideal identifications and the LCS form are parametrized by $H^2_{L,\rho_\lambda}$.
\end{proposition}
\begin{proof}
Write $\hat x=(x,0)$ and $\rho=\rho_\lambda$. A marked map has the form $F_s(x,\alpha)=(x,\alpha+s(x))$. Thus
\begin{align*}
 (F_s^*\omega-\omega)(\hat x,\hat y)&=s(y)(x)-s(x)(y),\qquad F_s^*\theta=\theta,\\
 [F_s\hat x,F_s\hat y]_{\Omega'}-F_s[\hat x,\hat y]_\Omega&=(0,(\Omega'-\Omega+d_\rho s)(x,y)).
\end{align*}
Hence $s\in C_L^1$, $\Omega'=\Omega-d_\rho s$. Taking $\Omega=0$ also gives $d_\rho C_L^1\subset Z^2_{L,\rho}$.
\end{proof}
\subsection{The two independent existence tests}
For fixed $(\fh,L,\lambda)$ define the vector space
\begin{equation}\label{eq:metricspace}
\cod_{L,\lambda}=\{k\in S^2\fh^*:(L_xk)(y,z)-(L_yk)(x,z)=\lambda(x)k(y,z)-\lambda(y)k(x,z)\}.
\end{equation}
\begin{theorem}\label{thm:lift}
The extension \eqref{eq:extension} with its prescribed LCS structure admits an integrable Born lift of signature $(2p,2q)$ with negative polarization $\fh^*$ if and only if
\begin{equation}\label{eq:obstacles}
[\Omega]_L=0,\qquad \cod_{L,\lambda}\text{ contains a form of signature }(p,q).
\end{equation}
All such lifts are obtained by choosing $s\in C_L^1$ with $\Omega+d_\rho s=0$ and a metric $k$ of the stated signature in \eqref{eq:metricspace}. The positive polarization is the graph of $s$ and $J(x,s(x))=(0,k^\flat x)$.
\end{theorem}
\begin{proof}
Put $s_x=(x,s(x))$, $U_s=\{s_x:x\in\fh\}$, $W=\fh^*$, $A s_x=k^\flat x$. Then
\begin{align*}
 \omega(s_x,s_y)&=s(y)(x)-s(x)(y),\\
 [s_x,s_y]-s_{[x,y]}&=(0,(\Omega+d_\rho s)(x,y)),\\
 [As_x,As_y]&=0,\qquad [As_x,s_y]+[s_x,As_y]=\rho(x)k^\flat y-\rho(y)k^\flat x\in W.
\end{align*}
Thus for $s\in C_L^1$ with $d_\rho s=-\Omega$, Theorem~\ref{thm:fixed} gives
\begin{equation}\label{eq:metriccocycle}
 N_J=0\iff \rho_\lambda(x)k^\flat y-\rho_\lambda(y)k^\flat x=k^\flat[x,y].
\end{equation}
Indeed
\[
 (d_\rho k^\flat)(x,y)(z)=(L_x k)(y,z)-(L_y k)(x,z)-\lambda(x)k(y,z)+\lambda(y)k(x,z).
\]
Every complement is a graph, so these identities also prove necessity.
\end{proof}
\begin{corollary}\label{cor:det}
Fix the negative polarization $W=\fh^*$. If $K_1,\ldots,K_r$ is a basis of $\cod_{L,\lambda}$, then a lift of some allowed signature exists if and only if $[\Omega]_L=0$ and the polynomial $\det(\sum_i t_iK_i)$ is not identically zero. A positive lift exists if and only if the class vanishes and the linear space intersects the positive definite cone.
\end{corollary}
\begin{proof}
For $K(t)=\sum t_i K_i$ over $\R$,
\[
 \det K\not\equiv0\iff\exists t:\det K(t)\ne0,\quad
 K(t)>0\iff \det K(t)_{1:j,1:j}>0\quad(1\le j\le n).
\]
\end{proof}
For $d_\rho s_0=-\Omega$, $s_0\in C_L^1$, the full parameter space before taking orbits is
\[
 \mathcal L_{W}^{2p,2q}\simeq
 (s_0+\ker(d_\rho|_{C_L^1}))\times
 \{k\in\cod_{L,\lambda}:\sgn k=(p,q)\},\qquad W=\fh^*.
\]
\begin{theorem}\label{thm:idealpol}
An integrable LCB Lie algebra with one ideal polarization is, after exchanging polarizations if necessary, a semidirect product $\fh\ltimes_b V$ with $V\simeq\fh$ abelian, where $(\fh,b,k,\lambda)$ is conformal Codazzi affine. The Lee form vanishes on $V$. Conversely every such datum gives an integrable LCB structure by the standard matched-pair tensors.
\end{theorem}
\begin{proof}
After $P\mapsto-P$ if necessary, $W\lhd\fg$. Equations \eqref{eq:torsionfree}--\eqref{eq:acod} give
\[
 a=0\Rightarrow [u,v]_- =0,\quad \mu(u)v=\mu(v)u
 \Rightarrow \mu=0\quad(n\ge2).
\]
The remaining identities are $R^b=T^b=0$ and \eqref{eq:cod}. Conversely set $a=\mu=0$, $\rho(x)=k^\flat b_x(k^\flat)^{-1}$, $L_x=-b_x^*-\lambda(x)\Id$ and apply Theorem~\ref{thm:mp}.
\end{proof}
\begin{example}
Let $\fh=\R t\oplus E$ be abelian, with Euclidean $k$, $t$ a unit vector orthogonal to $E$. Put $\lambda=\ell t^*$ for $\ell\ne0$, and $b_t=-\ell\Id$, $b_xt=-\ell x$, $b_xy=0$ for $x,y\in E$. These left multiplications commute and the product is symmetric. For $x\in E$ one has $b_t^*x-b_x^*t=-\ell x$; the other equations hold directly. Theorem~\ref{thm:idealpol} gives a nonzero-Lee positive example in every even dimension at least four.
\end{example}
\begin{example}
Take an abelian quotient $\fh$ of dimension $n\ge2$ and $L=0$, $\lambda\ne0$. The split extension exists by Lemma~\ref{lem:extension}. But \eqref{eq:metricspace} becomes $\lambda(x)k(y,z)=\lambda(y)k(x,z)$, so every solution has $\ker\lambda$ in its radical. The extension has no Born lift with this ideal polarization, despite $[\Omega]_L=0$. This is not a statement about lifts with a different polarization.
\end{example}

\begin{example}
Let $\fh=\spn(t,x)$ be abelian, $\lambda= t^*$, $L_t=-\Id$, $L_xt=-x$, $L_xx=0$. These left multiplications commute and their product is symmetric, so $L$ is flat torsion-free. Equation \eqref{eq:rho} gives $\rho(t)=0$, $\rho(x)x^*=t^*$ and $\rho(x)t^*=0$. The Euclidean metric $k$ in this basis satisfies \eqref{eq:metriccocycle}, because $\rho(t)k^\flat x=\rho(x)k^\flat t=0$. All two-cochains are cyclic cocycles in dimension two. But for every symmetric $s$, $(d_\rho s)(t,x)=-\rho(x)s(t)$ belongs to $\R t^*$. Thus $\Omega(t,x)=x^*$ defines a nonzero Lagrangian extension class and obstructs an ideal-polarized lift even though the metric condition is satisfied. Together with the preceding example this shows that the two tests cannot be omitted independently.
\end{example}

\subsection{Comparison with ordinary cohomology}
Write $\Alt s(x,y)=s(x)(y)-s(y)(x)$, $d_\lambda=d-\lambda\wedge$ on scalar forms and $\rho=\rho_\lambda$. The comparison in \cite[Section 5.5]{BC} has the following twisted form.
\begin{proposition}\label{prop:comparison}
For the forgetful map $\Phi:H^2_{L,\rho}\to H^2_\rho(\fh,\fh^*)$,
\[
 \ker\Phi\simeq
 \frac{\ker(d_\lambda:\Lambda^2\fh^*\to\Lambda^3\fh^*)}
 {\Alt Z^1_\rho(\fh,\fh^*)}.
\]
\end{proposition}
\begin{proof}
For $s:\fh\to\fh^*$, expanding \eqref{eq:rho} gives
\begin{align*}
 \cyc(d_\rho s)(x,y)(z)
 &=\cyc\big(s(z)(L_xy-L_yx)-s([x,y])(z)-\lambda(x)\Alt s(y,z)\big)\\
 &=d_\lambda(\Alt s)(x,y,z).
\end{align*}
For $d_\lambda\beta=0$, take $s_\beta(x)(y)=\beta(x,y)/2$. Then
\begin{align*}
 \Psi(\beta)&=[d_\rho s_\beta]_L,\quad
 [d_\rho s]_L=\Psi(\Alt s)\quad(d_\rho s\in Z^2_{L,\rho}),\\
 \Psi(\beta)=0&\iff\exists u\in C_L^1:\ s_\beta-u\in Z^1_\rho
 \iff\beta\in\Alt Z^1_\rho .
\end{align*}
Thus $\operatorname{im}\Psi=\ker\Phi$ with the stated kernel.
\end{proof}
\begin{theorem}\label{thm:sequence}
With $H^i_\lambda$ denoting scalar cohomology for $d_\lambda$, the sequence
\[
 H^1_\rho(\fh,\fh^*)\xrightarrow{\Alt_*}H^2_\lambda(\fh)
 \xrightarrow{\partial} H^2_{L,\rho}(\fh,\fh^*)
 \xrightarrow{\Phi} H^2_\rho(\fh,\fh^*)
\]
is exact at the two middle terms. In particular $\ker\Phi\simeq\operatorname{coker}\Alt_*$.
\end{theorem}
\begin{proof}
For $\alpha\in\fh^*$,
\[
 \Alt(d_\rho\alpha)(x,y)
 =-\alpha(L_xy-L_yx)-\lambda(x)\alpha(y)+\lambda(y)\alpha(x)
 =(d_\lambda\alpha)(x,y).
\]
The cyclic identity in Proposition~\ref{prop:comparison} sends one-cocycles to closed two-forms. The displayed identity sends coboundaries to exact forms, proving that $\Alt_*$ is well defined. Set $\partial[\beta]=[d_\rho s_\beta]_L$. Replacing $\beta$ by $\beta+d_\lambda\alpha$ changes $s_\beta$ by $d_\rho\alpha$ plus a symmetric map. Its differential therefore changes by a symmetric coboundary. Proposition~\ref{prop:comparison} now gives $\ker\partial=\operatorname{im}\Alt_*$ and $\operatorname{im}\partial=\ker\Phi$.
\end{proof}
\begin{corollary}
If $\fh$ is nilpotent and $\lambda\ne0$, ordinary splitting implies Lagrangian splitting for these extensions.
\end{corollary}
\begin{proof}
By the vanishing theorem of Dixmier \cite{Dix}, $H^2_\lambda(\fh)=0$ (see also the contraction below). The sequence makes $\Phi$ injective. The metric obstruction in Theorem~\ref{thm:lift} remains independent.
\end{proof}

\begin{example}
On $[t,x]=x$ take $\lambda=-t^*$ and, in the basis $(t,x)$,
\[
 L_t=\begin{pmatrix}-1&0\\0&0\end{pmatrix},\quad
 L_x=\begin{pmatrix}0&0\\-1&0\end{pmatrix},\quad
 \rho(t)=\diag(2,1),\quad \rho(x)=\begin{pmatrix}0&1\\0&0\end{pmatrix}.
\]
Then $[L_t,L_x]=L_x$, $L_tx-L_xt=x$ and
\[
 (d_\rho s)(t,x)=(s(x)(t)-s(t)(x))t^*,\quad
 d_\rho C_L^1=0,\quad \cod_{L,\lambda}=S^2\fh^* .
\]
For $s(t)=0$, $s(x)=t^*$, put $\Omega=d_\rho s$. Since $\Lambda^3\fh^*=0$,
\[
 \Omega(t,x)=t^*,\qquad [\Omega]_\rho=0,\quad [\Omega]_L\ne0,\quad
 \ker\Phi=\R[\Omega]_L.
\]
Even $k=\Id$ in this basis solves \eqref{eq:metriccocycle}. The obstruction is entirely in $\ker\Phi$.
\end{example}

\begin{corollary}\label{cor:marked}
Assume $[\Omega]_L=0$. For the automorphisms inducing the identity on both the quotient and the ideal, the orbit space of lifts with $W=\fh^*$ is
\[
 \mathcal L_W^{2p,2q}/\operatorname{Aut}_{\rm marked}
 \simeq \{k\in\cod_{L,\lambda}:\sgn k=(p,q)\}.
\]
\end{corollary}
\begin{proof}
By Proposition~\ref{prop:marked}, $F_u\in\operatorname{Aut}_{\rm marked}$ iff $u\in C_L^1\cap Z^1_\rho$. Moreover
\[
 F_u(s_x)=(s+u)_x,\qquad F_u(0,k^\flat x)=(0,k^\flat x),\qquad
 (s,k)\longmapsto(s+u,k).
\]
For two splittings $s,s'$ the unique such translation is $u=s'-s$. Thus the action on each fiber over $k$ is simply transitive.
\end{proof}

\section{Contact constructions and central extensions}\label{sec:contact}
Contact extensions provide examples where the Lee direction is explicit. We first keep the Reeb line fixed and then identify the extra compatibility required of a symplectic derivation on the quotient.

Let $(\fk,\alpha)$ be a contact Lie algebra, $R$ its Reeb vector ($\alpha(R)=1$, $\iota_Rd\alpha=0$), and $D$ a derivation with $\alpha\circ D=0$. It preserves $d\alpha$, annihilates $R$, and preserves $\ker\alpha$. On $\fg=\R t\ltimes_D\fk$ put $\theta=t^*$ and extend $\alpha$ by zero on $t$. Then
\[
\omega=d\alpha-\theta\wedge\alpha,
\]
is LCS of the first kind: $d\omega=\theta\wedge\omega$ and $\Lie_t\omega=0$, $\theta(t)=1$. Conversely, \cite[Theorem 5.9]{BM} gives this contact realization. The following criterion concerns Born data adapted to this chosen realization.
\begin{theorem}\label{thm:contact}
Let $\ker\alpha=F\oplus G$ be a Lagrangian splitting for $d\alpha$, with $A:F\to G$ an isomorphism such that $k(x,y)=d\alpha(x,Ay)$ is symmetric nondegenerate. Define
\[
U=\R t\oplus F,\quad W=\R R\oplus G,\quad
Jt=-R,\quad JR=t,\quad Jx=Ax,\quad Jy=-A^{-1}y
\]
for $x\in F,y\in G$, and let $P$ act by $+1,-1$ on $U,W$. These data are algebraic Born and are integrable exactly when
\begin{align}
[F,F]&\subset F,&[G,G]&\subset G,&D(F)&\subset F,&[R,G]&\subset G,\label{eq:contactp}\\
-[R,Ax]-J(-[R,x]+DAx)-Dx&=0,\label{eq:contactj1}\\
[Ax,Ay]-J([Ax,y]+[x,Ay])-[x,y]&=0.\label{eq:contactj2}
\end{align}
The last two identities hold for all $x,y\in F$. If $k$ is positive, so is $H$.
\end{theorem}
\begin{proof}
Since $\omega(t,R)=-1$ and $\Span{t,R}\perp_\omega\ker\alpha$,
\[
 H|_U=1\oplus k,\quad H|_W=(J|_W)^*(H|_U),\quad
 \alpha([F,F])=\alpha([G,G])=\alpha([R,G])=0.
\]
Hence $N_P=0\iff\eqref{eq:contactp}$. For $x,y\in F$,
\begin{align*}
 N_J(t,x)&=-[R,Ax]-J(-[R,x]+DAx)-Dx,\\
 N_J(x,y)&=[Ax,Ay]-J([Ax,y]+[x,Ay])-[x,y].
\end{align*}
Apply Theorem~\ref{thm:fixed} on $U$.
\end{proof}
The underlying LCS extension is the construction of \cite[Theorem 5.11]{BM}, with our sign convention for the central generator. We examine the extension of the Born operators.
\begin{theorem}\label{thm:central}
Let $(\fs,\sigma,P_0,J_0)$ be a symplectic Born Lie algebra and $D_0$ a symplectic derivation. Define
\begin{align*}
\fk&=\fs\oplus\R z,&[x,y]_{\fk}&=[x,y]_{\fs}-\sigma(x,y)z,&[z,\fk]&=0,\\
\fg&=\R t\ltimes_D\fk,&D|_{\fs}&=D_0,&Dz&=0.
\end{align*}
With $\alpha(z)=1$, $\alpha|_{\fs\oplus\R t}=0$, set $\omega=\sigma-\theta\wedge\alpha$, $\theta=t^*$. Extend $P_0,J_0$ by $Pt=t,Pz=-z,Jt=-z,Jz=t$. These data are integrable if and only if the base is integrable and $D_0$ commutes with both $P_0$ and $J_0$.
\end{theorem}
\begin{proof}
Let $F,G$ be the eigenspaces of $P_0$. Then
\[
 d\sigma=0,\quad \sigma(D_0x,y)+\sigma(x,D_0y)=0
 \Rightarrow \operatorname{Jac}_{\fk}=0,\quad D\in\operatorname{Der}\fk,\quad d\alpha=\sigma .
\]
For $x,y\in F$, $\sigma(J_0x,y)+\sigma(x,J_0y)=0$. Thus
\begin{align*}
 N_P=0&\iff N_{P_0}=0,\ D_0F\subset F,\\
 N_J(x,y)&=N_{J_0}(x,y),\qquad N_J(t,x)=-J_0[D_0,J_0]x .
\end{align*}
Since $[D_0,J_0]J_0=-J_0[D_0,J_0]$ and $G=J_0F$, this is equivalent to the asserted conditions. Finally $H=H_0\oplus I_2$.
\end{proof}
\begin{corollary}\label{cor:engel}
If $\fs$ is nilpotent and $D_0$ is nilpotent, then the extension is nilpotent. If all coefficients of the bracket, $\sigma$ and $D_0$ are rational in a suitable basis, the simply connected group has a cocompact lattice.
\end{corollary}
\begin{proof}
For $\fk^1=\fk$, $\fk^{i+1}=[\fk,\fk^i]$ and $X=ct+x$, $x\in\fk$,
\[
 \fs^m=0\Rightarrow\fk^m\subset\R z\Rightarrow\fk^{m+1}=0,\quad
 \ad_X|_{\fk^i/\fk^{i+1}}=c\bar D_i,\qquad \ad_X|_{\fg/\fk}=0.
\]
Thus $D^r=0\Rightarrow(\ad_X)^{1+mr}=0$. Apply Engel's theorem and, for rational constants, Malcev's criterion \cite{Malcev}.
\end{proof}

\section{Nilpotent LCS Lie algebras}\label{sec:nil}
Nilpotence forces the central part of the Lee kernel to be a line. We use this observation first for low nilpotency class and then under a positivity hypothesis, before constructing indefinite examples of higher class.

\subsection{An unrestricted two-step classification}
\begin{theorem}\label{thm:twostep}
Let $(\fg,\omega,\theta)$ be nilpotent of class at most two, with $\dim\fg=2n\ge4$ and $\theta\ne0$. Then $\fg\simeq\R\oplus\heis_{2n-1}$ and there is a basis $t,z,e_i,f_i$ ($1\le i\le n-1$), with dual basis $\tau,\alpha,\mu_i,\nu_i$, such that
\begin{equation}\label{eq:heis}
[e_i,f_j]=-\delta_{ij}z,\qquad \theta=\tau,\qquad
\omega=\sum_i\mu_i\wedge\nu_i-\tau\wedge\alpha,
\end{equation}
with all other brackets zero. In particular every prescribed nonzero-Lee LCS structure on a two-step nilpotent algebra admits a positive integrable Born lift. It also admits every allowed signature $(2p,2q)$.
\end{theorem}
\begin{proof}
Put $K=\ker\theta$, $Z_0=Z(\fg)\cap K$, $\theta(t_0)=1$. For $y\in K$, $z_0\in Z_0$,
\[
 \omega(y,z_0)=-\omega([t_0,y],z_0),\qquad
 [t_0,Z_0]=0\Rightarrow\omega|_{Z_0}=0 .
\]
Since $\theta\wedge\omega\ne0$ and $[\fg,\fg]\subset Z_0$,
\[
 0\ne[\fg,\fg]\subset Z_0\subset K^{\perp_\omega},\quad
 \dim K^{\perp_\omega}=1
 \Rightarrow [\fg,\fg]=Z_0=K^{\perp_\omega}.
\]
The scalar bracket has radical $Z(\fg)$, so $1\le\dim Z(\fg)\le2$ and $2n-\dim Z(\fg)\in2\mathbb Z$. Choose central $t,z$ with $\theta(t)=1$, $z\in Z_0$, $\omega(t,z)=-1$. On $E=\Span{t,z}^{\perp_\omega}$,
\[
 [x,y]=c(x,y)z,\qquad -c(x,y)=d\omega(t,x,y)=\omega(x,y).
\]
A Darboux basis of $E$ gives \eqref{eq:heis}. For $\epsilon_i=\pm1$, set
\[
 U=\Span{t,e_i},\quad W=\Span{z,f_i},\quad Jt=-\epsilon_0z,\quad Je_i=\epsilon_i f_i.
\]
Both factors are abelian, $[Je_i,e_j]+[e_i,Je_j]=(\epsilon_i-\epsilon_j)\delta_{ij}z=0$ and $H|_U=\diag(\epsilon_0,\ldots,\epsilon_{n-1})$. Apply Theorem~\ref{thm:fixed}.
\end{proof}
\begin{remark}
The normal form concerns the LCS pair itself, not only its underlying Lie algebra. It implies that all nonzero-Lee LCS pairs on two-step nilpotent algebras of a fixed even dimension are LCS-isomorphic. It does not classify all Born lifts on that normal form. The underlying nilpotent LCS structure theory is developed in \cite{BM}; the direct argument above additionally provides compatible Born lifts of every allowed signature.
\end{remark}
\subsection{The positive nilpotent case without rationality}
\begin{theorem}\label{thm:positive}
Let $(\fg,\omega,\theta)$ be a real nilpotent LCS Lie algebra of dimension $2n\ge4$, with $\theta\ne0$. It admits a positive integrable Born lift if and only if $\fg\simeq\R\oplus\heis_{2n-1}$. The same assertion holds for a negative definite lift. No rationality or lattice hypothesis is required.
\end{theorem}
\begin{proof}
Assume $H>0$, $N_J=0$. With $K,Z_0,t_0$ as above, the last nonzero lower central term $\fg^r$ satisfies
\[
 0\ne\fg^r\subset Z_0,\quad
 \omega((\Id+\ad_{t_0})K,Z_0)=0,\quad (\Id+\ad_{t_0})K=K
 \Rightarrow Z_0=K^{\perp_\omega}=\R z .
\]
For $z\ne0$, $H(Jz,K)=\omega(z,K)=0$, hence $\theta(Jz)\ne0$. Set
\[
 t=Jz/\theta(Jz),\quad E=\Span{t,z}^{\perp_H}=K\cap JK,\quad D=\ad_t .
\]
Then $N_J(z,x)=\theta(Jz)[D,J]x=0$, so $DK\subset K$, $DE\subset E$. For $p:\fg\to E$ along $\Span{t,z}$, $\sigma=\omega|_E$ and $[x,y]_E=p[x,y]$,
\[
 pJ=Jp,\quad E\simeq K/\R z,\quad
 d_E\sigma=0,\quad N_{J|_E}=pN_J|_{E\times E}=0,\quad \sigma(\cdot,J\cdot)>0 .
\]
Hano's theorem \cite{Hano} gives $[E,E]_E=0$. Normalize $\omega(t,z)=-1$ and write $[x,y]=\beta(x,y)z$ on $E$. Put $\mathcal D\gamma=\gamma(D\cdot,\cdot)+\gamma(\cdot,D\cdot)$. Then
\begin{align*}
 d\omega(t,x,y)=\sigma(x,y)&\iff \beta=-(\Id+\mathcal D)\sigma,\\
 Dz=0,\quad D\in\operatorname{Der}\fg&\Rightarrow \mathcal D\beta=0
 \Rightarrow (\Id+\mathcal D)\mathcal D\sigma=0 .
\end{align*}
Since $D^r=0$, $\mathcal D^{2r-1}=0$. Thus $\mathcal D\sigma=0$ and
\[
 [D,J]=0\Rightarrow D|_E\in\mathfrak{so}(E,H|_E),\qquad
 \|D|_E\|^2=-\tr(D|_E^2)=0.
\]
Hence $D=0$, $\beta=-\sigma$. The converse is Theorem~\ref{thm:twostep}, and $J\mapsto-J$ reverses $H$.
\end{proof}
\begin{remark}
Sawai \cite{Sawai} treats compact nilmanifolds with invariant complex structure. Ornea and Verbitsky \cite[Corollary 4.3 and proof of Theorem 5.2]{OV} first average on the compact quotient, then use a twisted potential on the Lie algebra. For invariant data the averaging step is unnecessary and their algebraic potential result already applies without a lattice. The proof above obtains centrality of the Lee vector directly from the positive K\"ahler quotient and nilpotence. Only sufficiency uses the two polarizations, with the original $\omega$ retained throughout.
\end{remark}

\subsection{Higher-step indefinite examples}
\begin{proposition}\label{prop:six}
The six-dimensional rational algebra with nonzero brackets
\[
[e_1,f_1]=f_2,\qquad [e_1,f_2]=-z,\qquad [e_2,f_1]=-z
\]
and central $t,z$ has an integrable nonzero-Lee Born structure of signature $(4,2)$. It is three-step nilpotent and not a Heisenberg product.
\end{proposition}
\begin{proof}
On $V=\Span{u_1,u_2}$ take $k=\left(\begin{smallmatrix}0&1\\1&0\end{smallmatrix}\right)$, $b_1u_1=u_2$, $b_1u_2=b_2u_i=0$. Then $b_i^*=b_i$, $[b_1,b_2]=0$ and $b_1u_2=b_2u_1$. Apply Theorems~\ref{thm:idealpol} and \ref{thm:central} with $D_0=0$:
\[
 \sigma=\mu_1\wedge\nu_2+\mu_2\wedge\nu_1,\quad
 \omega=\sigma-\tau\wedge\alpha,\quad \theta=\tau,\quad Je_i=f_i,\quad Jt=-z.
\]
Here $U=\Span{t,e_1,e_2}$, $W=JU$, $H\simeq k\oplus k\oplus I_2$, $\fg^2=\Span{f_2,z}$, $\fg^3=\R z$, $\fg^4=0$.
\end{proof}
\begin{proposition}
For every $n\ge4$, there exists a rational nilpotent algebra of dimension $2n$, with nonzero-Lee integrable Born structure of signature $(2n-2,2)$, not a Heisenberg product.
\end{proposition}
\begin{proof}
Take the abelian symplectic Born base $E\oplus E$, with $\dim E=n-1$. On a three-dimensional subspace choose the metric matrix and endomorphism
\[
K=\begin{pmatrix}0&0&1\\0&1&0\\1&0&0\end{pmatrix},\qquad Bu_1=0,\quad Bu_2=u_1,\quad Bu_3=-u_2.
\]
Extend $K$ by $I_{n-4}$ and $B$ by zero. With $D_0=B\oplus B$,
\[
 B^tK+KB=0,\quad B^3=0\ne B^2,\qquad [D_0,P_0]=[D_0,J_0]=0 .
\]
Theorem~\ref{thm:central} and Corollary~\ref{cor:engel} give a rational nilpotent extension with
\[
 \sgn H=(2n-4,2)+(2,0)=(2n-2,2),\quad
 [\fg,\fg]=\R z\oplus\operatorname{im}D_0,\quad \dim[\fg,\fg]=5.
\]
\end{proof}
\subsection{Twisted cohomology and exactness}
We recall the vanishing argument for a nontrivial character \cite{Dix}.
\begin{proposition}
If $\fg$ is nilpotent and $\theta$ a nonzero character, then $H^r(\Lambda^*\fg^*,d_\theta)=0$ for every $r$. In particular any such LCS form is $d_\theta$-exact.
\end{proposition}
\begin{proof}
Choose $\theta(X)=1$, $\Lie_X^m=0$ (since $\ad_X$ is nilpotent). Then
\[
 d_\theta\iota_X+\iota_Xd_\theta=\Lie_X-\Id,\quad
 [d_\theta,\Lie_X]=0,\quad h=-\iota_X\sum_{j=0}^{m-1}\Lie_X^j
 \Rightarrow d_\theta h+hd_\theta=\Id .
\]
\end{proof}
This exactness is a statement about the invariant twisted complex. It is independent of ordinary exactness of the Lee form on a compact quotient. The more general first-kind structure theorem for nilpotent LCS algebras is given in \cite{BM}.

\section{Almost abelian LCS Lie algebras}\label{sec:almost}
The restriction of the two-form to an abelian hyperplane has a one-dimensional radical. Its position relative to the largest complex subspace of the hyperplane controls the difference between definite and neutral lifts.

Let $\fg=\R t\ltimes_D\fa$, $\fa$ abelian of dimension $2n-1$. Write $Z=\ker(\omega|_{\fa})$; since $\fa$ is a hyperplane, $Z$ is one-dimensional and equals $\fa^{\perp_\omega}$. Set $\ell=\theta(t)$. Changing $t$ by an element of $\fa$ leaves $D=\ad_t|_\fa$ unchanged.
\begin{lemma}\label{lem:aa}
For every integrable complex structure $J$, $E=\fa\cap J\fa$ has dimension $2n-2$, is $J$-invariant and $D$-invariant, and $D|_E$ commutes with $J|_E$. For an LCS pair, if $n\ge3$ then $\theta|_\fa=0$. If $\theta|_\fa=0$, then $DZ\subset Z$ and
\begin{equation}\label{eq:confsymp}
\omega(Du,v)+\omega(u,Dv)=-\ell\omega(u,v)\quad(u,v\in\fa).
\end{equation}
\end{lemma}
\begin{proof}
Since $\dim\fa$ is odd, $\fa\ne J\fa$, so $JE=E$, $\dim E=2n-2$. For $t'=-Jz'$, $z'\in\fa\setminus E$, $\ad_{t'}|_\fa=cD$, $c\ne0$,
\[
 0=N_J(t',x)=-c(JDJx+Dx)\Rightarrow JDx=DJx\in\fa\quad(x\in E).
\]
Put $\sigma=\omega|_\fa$. Then $\theta|_\fa\wedge\sigma=0$ gives $\theta(Z)=0$. For $n\ge3$, on $\fa/Z$ the map $\beta\mapsto\beta\wedge\bar\sigma^{n-2}$ is injective, hence $\theta|_\fa=0$. In that case
\[
 \ell\sigma(u,v)=d\omega(t,u,v)=-\sigma(Du,v)-\sigma(u,Dv)\Rightarrow DZ\subset Z.
\]
\end{proof}
\subsection{Adapted normal forms}
\begin{theorem}\label{thm:adapted}
Assume $\theta=\ell t^*$, $\ell\ne0$, and a decomposition $\fa=\R z\oplus E_+\oplus E_-$, $U=\R t\oplus E_+$, $W=\R z\oplus E_-$ with $Jt=z$, $Jz=-t$, and $J$ identifying $E_+$ with $E_-$. Suppose $\omega(t,z)=\epsilon\ne0$ and the only other nonzero pairings are $\omega(x_+,y_-)=k(x,y)$ for a nondegenerate symmetric $k$. Then the data are integrable LCB if and only if
\begin{equation}\label{eq:adapted}
D=\operatorname{diag}(c,B,B),\qquad B+B^*=-\ell\Id,
\end{equation}
where $B$ acts on the common $(n-1)$-dimensional metric space. They are unimodular exactly when $c=(n-1)\ell$; all are of the second kind.
\end{theorem}
\begin{proof}
Using Lemma~\ref{lem:aa}, $Dz=cz$. For $x\in E_+$,
\begin{align*}
 N_P=0&\iff DE_+\subset E_+,\qquad N_J(t,x)=0\iff D(Jx)=JDx,\\
 \eqref{eq:confsymp}&\iff k(Bx,y)+k(x,By)=-\ell k(x,y).
\end{align*}
All remaining pairs in $U$ commute with their $J$-images inside $\fa$. Thus \eqref{eq:adapted} is necessary and sufficient. For $X=at+u$,
\[
 \tr\ad_X=a(c+2\tr B)=a(c-(n-1)\ell),\qquad
 (\Lie_X\omega)|_\fa=a\ell\omega|_\fa.
\]
Hence $\Lie_X\omega=0\Rightarrow\theta(X)=0$.
\end{proof}
\subsection{A complete positive existence criterion}
\begin{theorem}\label{thm:aapos}
Let $(\fg,\omega,\theta)$ be almost abelian with $\theta\ne0$ and $\theta|_\fa=0$. A positive integrable Born lift exists if and only if there is a $D$-invariant complement $E$ to $Z$ in $\fa$ and a Lagrangian splitting $E=F\oplus G$ for $\omega|_E$, with $D$ preserving $F,G$, and an isomorphism $A:F\to G$ such that $\omega(x,Ay)$ is positive definite symmetric and $D|_G A=AD|_F$.
Equivalently there exists a symplectic basis of $E$ in which $D|_E=\operatorname{diag}(B,B)$, $B+B^t=-\ell I$. In this case an adapted positive lift exists with an abelian ideal polarization. The criterion applies to every nonzero-Lee almost abelian LCS algebra of dimension at least six.
\end{theorem}
\begin{proof}
Let $E=\fa\cap J\fa$. Positivity gives $\omega(x,Jx)>0$ for $0\ne x\in E$, hence $\fa=Z\oplus E$. For each polarization $V$,
\[
 V\subset\fa\Rightarrow Z\subset V,\qquad
 V\not\subset\fa\Rightarrow \dim(V\cap\fa)=n-1,\quad D(V\cap\fa)\subset V\cap\fa.
\]
The first implication follows from $V=V^{\perp_\omega}$, the second from $[at+u,v]=aDv$ with $at+u\in V$, $a\ne0$, $v\in V\cap\fa$. Since $U\cap W=0$, choose $V$ avoiding $Z$. Projection $p:\fa\to E$ along $Z$ gives
\begin{align*}
 F&=p(V\cap\fa),\quad \dim F=n-1,\quad \omega|_F=0,\quad DF\subset F,\\
 G&=JF,\quad DG\subset G,\quad Jx\in F,\ x\in F\Rightarrow H(x,x)=0\Rightarrow x=0.
\end{align*}
Thus $E=F\oplus JF$. In an $H$-orthonormal basis $(e_i)$ of $F$ followed by $(Je_i)$, \eqref{eq:confsymp} gives $D|_E=B\oplus B$, $B+B^t=-\ell I$.
Conversely choose $t'\in t+E$ with $\omega(t',E)=0$ and normalize $\omega(t',z)=1$. Then
\[
 U=\R t'\oplus F,\quad W=\R z\oplus G\lhd\fg,\quad Jt'=z,\quad J|_F=A .
\]
Theorem~\ref{thm:adapted} applies. The dimension bound follows from Lemma~\ref{lem:aa}.
\end{proof}
\begin{corollary}
If a positive lift exists under the hypotheses of Theorem~\ref{thm:aapos}, the endomorphism induced by $D$ on $\fa/Z$ must be semisimple over $\mathbb C$, have all eigenvalues with real part $-\ell/2$, and be the direct sum of two identical real skew-shifted blocks as in \eqref{eq:adapted}. In particular each complex eigenvalue has even algebraic multiplicity.
\end{corollary}
\begin{proof}
$S=B+\ell I/2$ satisfies $S^t=-S$. Hence $S$ is semisimple, $\operatorname{Spec}(S)\subset i\R$ and $\chi_{\bar D}(s)=\chi_S(s+\ell/2)^2$.
\end{proof}
The distinction from the LCK condition (compare \cite{AO,AngOrig}) already occurs in dimension four. In a basis $t,z,e,f$ with coframe $\tau,\alpha,\mu,\nu$, put
\[
 D=0\oplus\begin{pmatrix}1&-1\\1&1\end{pmatrix},\quad
 \omega=\tau\wedge\alpha+\mu\wedge\nu,\quad \theta=-2\tau,\quad Jt=z,\quad Je=f.
\]
Here $d\omega=-2\tau\wedge\mu\wedge\nu$, $H=I_4$ and $N_J=0$ since $D$ commutes with $J$ on $\Span{e,f}$. Yet $\operatorname{Spec}(\bar D)=\{1+i,1-i\}$ has simple roots, excluding a positive Born lift. Theorem~\ref{thm:aa4} also excludes a neutral lift.
\subsection{Complete four-dimensional almost abelian existence criterion}
\begin{theorem}\label{thm:aa4}
Let $(\fg,\omega,\theta)$ be a four-dimensional almost abelian LCS algebra with $\theta\ne0$. Fix a three-dimensional abelian ideal $\fa$, a transverse $t$ and $D=\ad_t|_\fa$, and let $Z=\R z=\ker(\omega|_\fa)$.
\begin{enumerate}
\item If $\theta|_\fa=0$, write $Dz=cz$ and $r=-\theta(t)/2$. A positive lift exists exactly when $\fa=Z\oplus E$ with $D|_E=r\Id$. An indefinite lift of signature $(2,2)$ exists exactly when either this condition holds or $\dim\ker(D-c\Id)\ge2$.
\item If $\theta|_\fa\ne0$, a lift exists (in either signature) exactly when $\operatorname{rank}D=1$. In this case lifts of both signatures exist.
\end{enumerate}
These conditions concern the prescribed LCS pair, and include non-adapted neutral structures.
\end{theorem}
\begin{proof}
Write $E=\fa\cap J\fa$, $\sigma=\omega|_\fa$. By Lemma~\ref{lem:aa},
\[
 D|_E=aI+bJ,\quad
 \rk(\sigma|_E)=2\iff\fa=Z\oplus E,\qquad
 \sigma|_E=0\iff Z\subset E .
\]
In the first case $H|_E$ is definite. In the second, $H|_E=0$, so $\sgn H=(2,2)$.

\emph{Case $\theta|_\fa=0$.} If $\fa=Z\oplus E$, projection as in Theorem~\ref{thm:aapos} gives a real invariant line in $E$. Thus
\[
 b=0,\qquad 2a=\tr(D|_E)=-\theta(t),\qquad D|_E=rI.
\]
Conversely use \eqref{eq:adapted} with independent signs on the two complex lines. If $Z\subset E$, then
\[
 Dz=cz,\quad D(Jz)=cJz\Rightarrow\dim\ker(D-cI)\ge2.
\]
For the converse choose $f\in\ker(D-cI)\setminus Z$, $w\in\fa$ with $\omega(f,w)=\omega(z,t)$. Replace $t$ by $t-\omega(f,t)w/\omega(f,w)$. Set
\[
 U=\Span{t,f},\quad W=\Span{z,w},\quad Jz=f,\quad Jt=w,\quad
 H|_U=\begin{pmatrix}0&\omega(z,t)\\\omega(z,t)&0\end{pmatrix}.
\]
Then $[U,U]\subset U$, $[W,W]=0$, $N_J(t,f)=J(cz)-cf=0$.

\emph{Case $\theta|_\fa\ne0$.} Since $\theta(z)=0$,
\begin{equation}\label{eq:nonann}
 -\omega(Dz,v)=\theta(v)\omega(t,z)\quad(v\in\fa),\qquad Dz\notin Z.
\end{equation}
If $\fa=Z\oplus E$, then $0\ne\theta|_E$, $\theta D=0$, hence $a^2+b^2=0$ and $\rk D=1$. Otherwise $Dz\in E\setminus Z$, so $b\ne0$. Thus
\[
 \chi_D(s)=((s-a)^2+b^2)(s-d),\quad d\in\R,
\]
with exactly one real eigenline and none in $E$. Two transverse polarizations give two distinct invariant lines $U\cap\fa,W\cap\fa$. If $W\subset\fa$, then $J(U\cap\fa)\subset W\subset\fa$, hence $U\cap\fa\subset E$, again impossible. Exchange $U,W$ for the other case.

Conversely $\rk D=1\Rightarrow\fa=Z\oplus\ker D$. Arrange $\omega(t,\ker D)=0$ by translation, and choose $e,f\in\ker D$, $\omega(e,f)=1$. Then
\[
 U=\Span{t,e},\quad W=\Span{z,f},\quad Jt=\epsilon z,\quad Je=\delta f,\quad
 N_J(t,e)=-\delta JDf-De=0 .
\]
The signs $\epsilon,\delta=\pm1$ give $H|_U=\diag(\epsilon\omega(t,z),\delta)$.
\end{proof}
\begin{example}
Take $[t,z]=z$, $[t,e]=e$, $[t,f]=3f$, with $\omega=\tau\wedge\alpha+\mu\wedge\nu$, $\theta=-4\tau$. Here $c=1$, $r=2$, and $\dim\ker(D-I)=2$. Theorem~\ref{thm:aa4} gives a neutral lift but no positive lift. Explicitly $U=\spn(t,e)$, $W=\spn(z,f)$, $Jz=e$, $Jt=-f$ (with $J^2=-\Id$) gives the lift: the sign matches $\omega(e,-f)=\omega(z,t)=-1$. The metric is neutral. This demonstrates why the adapted family alone cannot classify all indefinite lifts.
\end{example}
\begin{corollary}\label{cor:nil4}
A four-dimensional nilpotent Lie algebra with a prescribed nonzero-Lee LCS structure admits an integrable Born lift if and only if it is $\R\oplus\heis_3$. Both positive and neutral signatures occur for every such LCS pair.
\end{corollary}
\begin{proof}
By \cite[Proposition 5.19]{BM} the candidates are $\R\oplus\heis_3$ and $(0,0,12,13)$. Use Theorem~\ref{thm:twostep} for the first. In the second, $D=J_3(0)$ on the abelian ideal, so Lemma~\ref{lem:aa} would give
\[
 D|_E\in\End_{\mathbb C}(E)\simeq\mathbb C,\quad D^3=0
 \Rightarrow E\subset\ker D,\qquad 2=\dim E>\dim\ker D=1.
\]
\end{proof}

\section{Six-dimensional nilpotent classification}\label{sec:nil6}
Here $(a_1,\ldots,a_6)$ records the differentials of a dual basis and $ij=e^i\wedge e^j$. We derive the list directly by combining the central ideal of \cite[Theorem 4.1]{Andrada} with a reduction of the prescribed form. This also provides a check against \cite[Proposition 5.21 and Table 2]{BM}. For the broader classification of nilpotent algebras carrying complex structures see \cite{Salamon}.
\begin{lemma}\label{lem:centralred}
For any nilpotent nonzero-Lee LCS algebra, $Z(\fg)\cap\ker\theta$ is one-dimensional, and equals $(\ker\theta)^{\perp_\omega}$. In particular $\dim Z(\fg)\le2$. If $\dim Z(\fg)=2$, the prescribed LCS pair is a central construction of the form of Theorem~\ref{thm:central} with $D_0=0$, where the base is a nilpotent symplectic Lie algebra (without assuming Born data on the base).
\end{lemma}
\begin{proof}
The first calculation in Theorem~\ref{thm:positive} up to $Z_0=K^{\perp_\omega}$ uses only nilpotence and the LCS equation. Hence $\dim Z(\fg)=1+\rk(\theta|_{Z(\fg)})$. If $\dim Z(\fg)=2$, take central $t,z$ with $\theta(t)=1$, $z\in Z_0$, $\omega(t,z)=-1$. For $\alpha=-\iota_t\omega$,
\[
 d\alpha=\iota_t(\theta\wedge\omega)=\omega+\theta\wedge\alpha,\quad
 \alpha(z)=1,\quad \ker(d\alpha|_K)=\R z.
\]
Thus $\fs=K/\R z\simeq K\cap\ker\alpha$ as vector spaces. For horizontal $x,y$,
\[
 \sigma(\bar x,\bar y)=d\alpha(x,y),\quad
 [x,y]=\widetilde{[\bar x,\bar y]}-\sigma(\bar x,\bar y)z,\quad [t,\fg]=0 .
\]
\end{proof}
\begin{lemma}\label{lem:symp4}
Every symplectic form $\sigma$ on $\fs=\R\oplus\heis_3$ admits an integrable symplectic Born lift of signature $(2,2)$.
\end{lemma}
\begin{proof}
Write $[\fs,\fs]=\R z_0$. For $c\in Z(\fs)$,
\[
 d\sigma(x,y,c)=-\sigma([x,y],c)=0\Rightarrow Z(\fs)=Z(\fs)^{\perp_\sigma}.
\]
Choose horizontal $x,y$ with $\sigma(x,z_0)\ne0$, $\sigma(y,z_0)=0$, and $c\in Z(\fs)\setminus\R z_0$ with $\sigma(x,c)=0$. Then $s=\sigma(c,y)\ne0$. Set
\[
 U=\Span{x,c},\ W=\Span{y,z_0},\ Ax=y,\ Ac=\frac{s}{\sigma(x,z_0)}z_0,\quad
 k=\begin{pmatrix}\sigma(x,y)&s\\s&0\end{pmatrix}.
\]
Both subalgebras are abelian, $[Ax,c]+[x,Ac]=0$, $\det k=-s^2<0$.
\end{proof}
\begin{theorem}\label{thm:nil6}
Let $(\fg,\omega,\theta)$ be a six-dimensional nilpotent LCS Lie algebra with $\theta\ne0$. It admits a compatible integrable Born lift if and only if the underlying Lie algebra is isomorphic to one of
\begin{equation}\label{eq:sixlist}
\begin{split}
&(0,0,0,0,0,12+34)=\R\oplus\heis_5,\\
&(0,0,0,0,12,15+23).
\end{split}
\end{equation}
For the first algebra every prescribed LCS pair admits all allowed signatures. For the second every prescribed LCS pair admits an indefinite lift of signature $(4,2)$ (and $(2,4)$), but no positive or negative definite lift.
\end{theorem}
\begin{proof}
By \cite[Theorem 4.1 and Section 5]{Andrada} there exists a two-plane $C\subset Z(\fg)$ with $PC=JC=C$. Lemma~\ref{lem:centralred} yields
\[
 C=Z(\fg)=\Span{t,z},\qquad
 \fg/C\simeq K/\R z=\fs,\qquad \bar N_J=\bar N_P=0 .
\]
Here $K=\ker\theta$. The quotient inherits a complex-product pair. Its symplectic form comes separately from $d\alpha$. The four-dimensional nilpotent possibilities are
\[
 \R^4,\quad \R\oplus\heis_3,\quad (0,0,12,13).
\]
The last is excluded by the $J_3(0)$ argument of Corollary~\ref{cor:nil4}, independent of any Lee form.

If $\fs=\R^4$, Darboux coordinates give $de^6=e^{12}+e^{34}$ and $de^i=0$ for $i\le5$. Apply Theorem~\ref{thm:twostep}.

If $\fs=\R\oplus\heis_3$, use $x,y,c$ from Lemma~\ref{lem:symp4}. Replace $y$ by $y-\sigma(x,y)z_0/\sigma(x,z_0)$ and scale it so $\sigma(x,-[x,y])=1$. Scale $c$ so $\sigma(y,c)=1$. These changes do not alter the central direction of the bracket. More explicitly, after the first change $\sigma(x,y)=0$ and $\sigma(y,z_0)=0$. Scaling $y$ changes $-[x,y]$ by the same factor, which gives the stated normalization since $\sigma(x,z_0)\ne0$. The equality $\sigma(c,z_0)=0$ ensures that $\sigma(y,c)$ stays nonzero. The four pairings other than the two normalized ones vanish by the choice of $c$ and the isotropy of the centre. Choosing horizontal representatives in $\ker\alpha$ then fixes the central component of every bracket by $-\sigma$.
In the base frame $(e_1,e_2,e_3,e_5)=(x,y,c,-[x,y])$,
\[
 de^5=e^{12},\qquad \sigma=e^{15}+e^{23}.
\]
Adjoining $e_4=t$, $e_6=z$ gives $de^6=\sigma$ and $\omega=\sigma-e^4\wedge e^6$. Conversely the two types have respectively $\dim[\fg,\fg]=1,2$. In either case the last lower central term is $\R z$, and $\dim[\fs,\fs]=\dim[\fg,\fg]-1$ for every prescribed pair. For the second type,
\[
 (2,2)\xrightarrow[ D_0=0 ]{\text{Theorem }\ref{thm:central}}(4,2)
 \xrightarrow{J\mapsto-J}(2,4),\qquad \fg^3\ne0 .
\]
Theorem~\ref{thm:positive} excludes both definite signs.
\end{proof}
\begin{remark}
In Proposition~\ref{prop:six} the ordered basis $(e_1,f_1,e_2,t,-f_2,-z)$ gives the second set of structure equations in \eqref{eq:sixlist}. The normalizations classify existence for the prescribed pair. They need not preserve a given choice of $P,J$.
\end{remark}

\paragraph{The compact example of Bazzoni and Marrero.}
On the nilmanifold of \cite[Theorem 3.9]{BM} take the invariant coframe
$(e^1,\ldots,e^6)=(\alpha,\beta,\gamma,dt,\delta,\eta)$ in their notation.
Thus $de^5=e^{12}$, $de^6=e^{15}+e^{23}$ and their LCS pair is
$\omega=de^6-e^4\wedge e^6$, $\theta=e^4$. For the dual frame $E_i$, put
\[
 U=\Span{E_1,E_3,E_4},\qquad
 JE_1=E_2,\quad JE_3=-E_5,\quad JE_4=-E_6,\qquad W=JU .
\]
Extend by $J^2=-\Id$ and take $P|_U=\Id$, $P|_W=-\Id$. Both spaces are abelian and Lagrangian. For distinct basis vectors of $U$, all mixed sums vanish termwise except for the cancellation below. In the indicated basis we obtain
\[
 [JE_1,E_3]+[E_1,JE_3]=-E_6+E_6=0,\qquad
 [H|_U]=\begin{pmatrix}0&-1&0\\-1&0&0\\0&0&1\end{pmatrix}.
\]
Thus Theorem~\ref{thm:fixed} gives an invariant integrable lift of signature $(4,2)$ on the quotient. Replacing $J$ by $-J$ gives $(2,4)$. Indefiniteness explains why these lifts are compatible with the obstruction to a positive locally conformally K\"ahler metric in \cite[Theorem 3.9]{BM}.

\section{Further obstructions and an effective general test}\label{sec:obstruct}
We begin with obstructions to the separate complex and product structures. The reductive and affine examples then show how the prescribed form further restricts the signature. Polynomial equations give a general test beyond these families.

\begin{example}
Let $\fg=\R t\ltimes_D\R^3$, with $D=\operatorname{diag}(1,2,3)$ in the basis $(z,e,f)$. Set $\omega=\tau\wedge\alpha+\mu\wedge\nu$, $\theta=-5\tau$. Then $d\omega=-5\tau\wedge\mu\wedge\nu$ and $d\theta=0$, so this is LCS. If an integrable complex structure existed, Lemma~\ref{lem:aa} would give a real invariant two-plane on which $D$ commuted with a complex structure. Since all eigenvalues of $D$ are real and distinct, every invariant two-plane has two distinct real eigenvalues and cannot admit such a commuting structure. Thus no integrable Born lift exists in any signature. In particular algebraic existence and integrable existence are genuinely different.
\end{example}
\begin{proposition}
The algebra $\R\oplus\mathfrak{su}(2)$ admits nonzero-Lee LCS structures but no integrable Born lift for any such structure.
\end{proposition}
\begin{proof}
A contact form $\alpha$ on $\mathfrak{su}(2)$ gives $\omega=d\alpha-t^*\wedge\alpha$. For $p:\fg\to\mathfrak{su}(2)\simeq(\R^3,\times)$,
\[
 U\le\fg,\ \dim U=2\Rightarrow \dim pU=1
 \Rightarrow \ker p\subset U
\]
since $x\times y\notin\Span{x,y}$ for independent $x,y$. Hence $U\cap W\supset\ker p\ne0$.
\end{proof}
\begin{example}
On $\fg=\R t\oplus\mathfrak{sl}(2,\R)$ choose generators $h,e,f$ with $[h,e]=2e$, $[h,f]=-2f$, $[e,f]=h$. Take $\theta=t^*$, $\alpha(h)=1$, $\alpha(t)=\alpha(e)=\alpha(f)=0$, and $\omega=d\alpha-\theta\wedge\alpha$. It is LCS, since $\alpha$ is contact on $\mathfrak{sl}(2,\R)$. Put
\[
U=\spn(h-2t,e),\qquad W=\spn(h+2t,f).
\]
These are complementary Lagrangian subalgebras. With $x=h-2t$, $y=e$, $u=h+2t$, $v=f$, set $Ax=2v$, $Ay=-u/2$. The pairing matrix for $\omega|_{U\times W}$ is $\operatorname{diag}(4,-1)$, hence the metric on $U$ has matrix $\left(\begin{smallmatrix}0&-2\\-2&0\end{smallmatrix}\right)$. The signature is $(1,1)$. Indeed $[x,y]=2y$, $[Ax,Ay]=-2v$, and
\[
[Ax,y]+[x,Ay]=-2h=-x-u.
\]
Thus $A\pi_U([Ax,y]+[x,Ay])=-2v$ and $\pi_W([Ax,y]+[x,Ay])=-u=A[x,y]$. Theorem~\ref{thm:fixed} gives an integrable LCB lift of signature $(2,2)$. This does not classify all LCS structures on the noncompact reductive algebra.
\end{example}

\begin{theorem}\label{thm:reductive4}
Let $(\fg,\omega,\theta)$ be non-solvable of dimension four with $\theta\ne0$. Then $\fg$ is either $\R\oplus\mathfrak{su}(2)$ or $\R\oplus\mathfrak{sl}(2,\R)$. In the compact case no integrable Born lift exists. In the noncompact case every prescribed LCS pair admits a lift. More precisely, choose a central $t$ with $\theta(t)=1$, put $\alpha=-\iota_t\omega$, and write $a_0=\alpha(h), b_0=\alpha(e), c_0=\alpha(f)$ in a standard $\mathfrak{sl}(2,\R)$ basis. Then $\Delta=a_0^2+4b_0c_0\ne0$. A definite lift exists exactly when $\Delta<0$; a neutral lift exists exactly when $\Delta>0$.
\end{theorem}
\begin{proof}
By Levi decomposition, $[\fs,\R t]=0$ since $\fs=[\fs,\fs]$ and $\End(\R t)$ is abelian. The compact case was excluded above. For $\fs=\mathfrak{sl}(2,\R)$,
\[
 \alpha=-\iota_t\omega,\quad \omega=d\alpha-\theta\wedge\alpha,\qquad
 (\alpha\wedge d\alpha)(h,e,f)=-a_0^2-4b_0c_0=-\Delta\ne0 .
\]
For the Killing form $K$, $8K^{-1}(\alpha|_\fs,\alpha|_\fs)=\Delta$. Each two-dimensional subalgebra of $\fs$ is a split Borel: centralizers of nonzero elements are lines, and $[u,v]=2v$ forces $K(v,v)=0$, so $v$ is nilpotent and $u$ split.

\emph{Excluding the central line.} Up to exchange and a Borel basis, $t\in U$ implies
\[
 U=\Span{t,x=f+ih+je},\quad W=\Span{u=h+dt,e},\quad At=pu+qe,\quad Ax=mu+se .
\]
The graph character of $W$ kills $e$. With $M=[At,x]$, Theorem~\ref{thm:fixed} gives
\begin{align*}
 0=\pi_W M&=(2pi+q)u+(4pj-2iq)e\Rightarrow p\ne0,\quad M=-2px,\\
 2(ps-qm)e&=[At,Ax]=-2pAx\Rightarrow m=s=0,
\end{align*}
contradicting invertibility.

\emph{Two distinct Borels.} Their invariant lines in $\R^2$ form a basis. In the associated root frame, recompute $a_0,b_0,c_0$ and put
\[
 U=\Span{x=h+at,y=e},\quad W=\Span{u=h+bt,v=f},\quad
 Ax=pu+qv,\quad Ay=ru+sv,\quad d=b-a\ne0 .
\]
The two Borels must be distinct because their sum projects onto $\fs$. The two invariant real lines determine opposite upper and lower triangular subalgebras. Their characters vanish on the root lines, and complementarity amounts to $a\ne b$. In particular $h=(bx-au)/d$, which accounts for both projection coefficients below.
Now $M=[Ax,y]+[x,Ay]=2py-q(bx-au)/d-2sv$. Hence
\begin{align*}
 2Ay=\pi_WM&\iff s=0,\quad 2r=qa/d,\\
 [Ax,Ay]=A\pi_U M&\iff 2qr=-q^2b/d,\quad p(2r-qb/d)=0 .
\end{align*}
Since $qr\ne0$, $a=-b$, $p=0$, $r=-q/4$. Isotropy and symmetry read
\[
 (2+a)b_0=(2-b)c_0=0,\qquad (d-4)a_0=0.
\]
Thus $\Delta\ne0\Rightarrow(a,b)=(-2,2)$. Conversely for every $q\ne0$ these values give
\[
 Ax=qv,\qquad Ay=-qu/4,\qquad
 k=q\begin{pmatrix}4c_0&-a_0\\-a_0&-b_0\end{pmatrix},\quad\det k=-q^2\Delta.
\]
The determinant fixes the signature type and $q\mapsto-q$ changes its sign.
\end{proof}

\begin{corollary}\label{cor:orbits}
For a fixed pair on $\R\oplus\mathfrak{sl}(2,\R)$ with $\theta\ne0$, ordered integrable lifts modulo $\operatorname{Aut}(\fg,\omega,\theta)$ are parametrized by
\[
 \{(A_0,B_0,C_0)\in\R^3:A_0^2+4B_0C_0=\Delta\}.
\]
\end{corollary}
\begin{proof}
First suppose the positive plane projects to the first of the two Borels used in Theorem~\ref{thm:reductive4}. This convention is always possible by ordering their invariant lines. The common Cartan line has a unique generator $h$ acting by $2$ on the derived line of the first Borel. Choosing $e$ on that line fixes $f$ by $[e,f]=h$. The change $e'=e/q$, $f'=qf$ makes $J(h-2t)=f'$ and $Je'=-(h+2t)/4$. The resulting frame is unique. Its three values of $\alpha$ are $(a_0,b_0/q,qc_0)$.

An equivalence sends the normalized frame to the normalized frame and preserves $\alpha=-\iota_t\omega$. Conversely equality of the triples gives a bracket-preserving frame map preserving $\theta,\alpha$, hence $\omega$ and the ordered operators. To see surjectivity, identify covectors by the Killing form with traceless real matrices. A fixed nonzero $\Delta$ fixes their characteristic polynomial, which has distinct complex roots. Any two real matrices with that polynomial are similar over $\R$ by the cyclic basis normal form. Conjugation carries one root frame to another and realizes every triple. The converse construction of Theorem~\ref{thm:reductive4} with $q=1$ completes the proof.
\end{proof}

\subsection{Fixed-form classification on the two affine algebras}\label{sec:affine4}
We use the common presentation $\fg=A\ltimes A$, where $A$ is either $\mathbb C$ or $\R\oplus\R$ as a real commutative associative algebra, with bracket
\[
[(a,u),(b,v)]=(0,av-bu).
\]
Denote the translation ideal by $N=0\oplus A$. Use an ordered basis $t_1,t_2$ of the first copy and $x_1,x_2$ of $N$ corresponding to $(1,i)$ for $\mathbb C$ and the two coordinate idempotents for $\R\oplus\R$. Write $\tau_1,\tau_2,\xi_1,\xi_2$ for the dual basis. In either presentation every character vanishes on $N$. Write
\begin{equation}\label{eq:affform}
\begin{split}
\theta&=l_1\tau_1+l_2\tau_2,\\
\omega&=q\tau_1\wedge\tau_2+\sum_{i,j=1}^2 m_{ij}\tau_i\wedge\xi_j+f\xi_1\wedge\xi_2,\\
M&=(m_{ij}),\qquad \Pi=qf-\det M\ne0.
\end{split}
\end{equation}
Here $\Pi$ is the Pfaffian in the displayed basis; $\omega$ is assumed to satisfy the LCS equation and $\theta\ne0$ throughout.

\begin{lemma}\label{lem:affgraph}
For either affine algebra, a two-dimensional subalgebra transverse to $N$ is an abelian graph
\[
U_u=\{(a,au):a\in A\}\quad(u\in A).
\]
If a complex-product splitting has such a polarization, then the other polarization is also abelian. In coordinates obtained by sending $U_u$ to $A\oplus0$ by the Lie algebra automorphism $(a,v)\mapsto(a,v-au)$, write the other polarization as $W=\{(Bv,v):v\in A\}$, with $B$ real linear. The isomorphism defining the complex structure has translation component $v=as$ for a unit $s\in A$; abelianity of $W$ forces $B$ to be multiplication by a fixed element of $A$.
\end{lemma}
\begin{proof}
The projection to the first copy restricts to a linear isomorphism on a transverse plane. A bracket in this plane has zero projection, so it must vanish. This explains why the graph constraint is stronger than an arbitrary linear splitting.
For a graph map $F$, $[(a,Fa),(b,Fb)]=(0,aFb-bFa)$ belongs to the graph iff $aFb=bFa$, equivalently $Fa=aF1$. Translate the graph to $U=A\oplus0$. Write $Ja=(BGa,Ga)$, $G\in\mathrm{GL}(A)$. Then
\[
 M=[Ja,b]+[a,Jb]=(0,aGb-bGa)\in N,\quad \pi_W M=J[a,b]=0.
\]
Hence $M\in U\cap N=0$, $Ga=as$, $s=G1\in A^\times$, $[Ja,Jb]=J\pi_U M=0$. Finally $(Bv)w=(Bw)v\iff Bv=vB1$.
\end{proof}

\begin{theorem}\label{thm:affCfixed}
In \eqref{eq:affform} for $A=\mathbb C$, let $R=\left(\begin{smallmatrix}0&-1\\1&0\end{smallmatrix}\right)$ be multiplication by $i$ on translations. Then the allowed signatures of compatible integrable Born lifts are exactly as follows:
\begin{enumerate}
\item If $f=0$, necessarily $l_1\ne-1$. A definite lift exists exactly when $l_1<-1$, and a neutral lift exists exactly when $l_1>-1$.
\item If $f\ne0$, necessarily $(l_1,l_2)=(-2,0)$. A lift exists exactly when $\Pi<0$, and all lifts are definite.
\end{enumerate}
Whenever a definite lift exists, both signs are realized.
\end{theorem}
\begin{proof}
For rows $m_i$ of $M$, the LCS equation on $(t_1,t_2,v)$ and $(t_i,x_1,x_2)$ gives
\begin{equation}\label{eq:affClcs}
 m_1(R+l_2I)=(1+l_1)m_2,\qquad (l_1+2)f=l_2 f=0.
\end{equation}
If $\dim(U\cap N)=1$, multiplication by $p(U)$ preserves this real line, whence $p(U)=\R1$ for $p:\fg\to\mathbb C$. Two such projections cannot span $\mathbb C$. Thus a graph polarization exists. By Lemma~\ref{lem:affgraph}, after translating it to the first copy,
\[
 k=M'[s,Rs],\quad k=k^t\iff(m'_1R-m'_2)s=0,\quad
 \det k=\det M'\|s\|^2.
\]
Here primes refer to the new frame. The equation for $s$ always has a nonzero solution. The graph condition before translation is
\[
 \omega((1,u),(i,Ru))=q+(m_1R-m_2)u+f\|u\|^2=0.
\]
\emph{If $f=0$}, $M'=M$, $\det M\ne0$, $\det(R+l_2I)=1+l_2^2>0$. Thus $l_1\ne-1$ and
\[
 m_1R-m_2=l_1m_2-l_2m_1\ne0,\qquad \det M=-\|m_1\|^2/(1+l_1).
\]
The graph equation is solvable. Take $W=N$ and use the determinant above.

\emph{If $f\ne0$}, $m_2=-m_1R$, $(l_1,l_2)=(-2,0)$. Completing the square gives
\[
 \|u+(m_1R)^t/f\|^2=(\|m_1\|^2-qf)/f^2=-\Pi/f^2.
\]
For $\Pi>0$ there is no graph. For $\Pi<0$ choose distinct solutions $u,v$. Then $u-v\in\mathbb C^\times$ gives $U_u\oplus U_v=\fg$. After translation $q'=0$, $m'_2=-m'_1R$, $\det M'=\|m'_1\|^2>0$. For either case the abelian graph equations reduce to $a(bs)=b(as)$, proving sufficiency and the signature claims.
\end{proof}

\begin{theorem}\label{thm:affRRfixed}
In \eqref{eq:affform} for $A=\R\oplus\R$, put $B=m_{11}$, $C=m_{12}$, $D=m_{21}$, $E=m_{22}$. If $f=0$, a compatible integrable Born lift exists exactly when $CD\ne0$. In that case it is definite when $(BE-CD)CD>0$, and neutral when $(BE-CD)CD<0$; no lift of the other signature type exists. If $f\ne0$, a neutral lift always exists and no definite lift exists.
\end{theorem}
\begin{proof}
The LCS equations reduce to
\begin{equation}\label{eq:affRRlcs}
 (1+l_1)D=l_2B,\quad (1+l_2)C=l_1E,\qquad (1+l_1)f=(1+l_2)f=0.
\end{equation}
Write $M_a=\diag(a_1,a_2)$ for multiplication. If $JN=N$, put $J_0=\bar J$, $J_1=J|_N$. For $1=(1,1)$,
\[
 N_J((1,0),(0,v))=0\Rightarrow [M_{J_01},J_1]=0
 \Rightarrow J_01\in\R1 ,
\]
impossible since a nonscalar diagonal matrix has two real eigenlines.

\emph{Without a transverse graph}, take $U=\Span{X,V}$, $W=\Span{Y,Z}$, $N=\Span{V,Z}$,
\[
 [X,V]=aV,\quad [Y,Z]=bZ,\quad AX=pY+q_0Z,\quad AV=rY+sZ .
\]
Then $r\ne0$ since $JN\ne N$. Write $[AX,V]+[X,AV]=mV+nZ$. Theorem~\ref{thm:fixed} gives
\[
 a(rY+sZ)=nZ,\quad (ps-q_0r)bZ=m(rY+sZ)
 \Rightarrow a=b=m=n=0 .
\]
Thus each projection annihilates its translation line. Up to exchange these are opposite coordinate axes, so
\[
 X=t_1+u_1x_1,\quad V=x_2,\quad Y=t_2+v_2x_2,\quad Z=x_1,\quad
 C+fu_1=D-fv_2=0 .
\]
Here $[Y,V]=V$, $[X,Z]=Z$, $[X,Y]=0$, hence $mV+nZ=pV+sZ=0$.

\emph{If $f=0$}, $\det M\ne0$ and $(C,D)\ne(0,0)$ by \eqref{eq:affRRlcs} and $\theta\ne0$. A graph is necessary and $q+Cu_2-Du_1=0$ is solvable. Translation preserves $M$. Lemma~\ref{lem:affgraph} gives
\[
 k=M\diag(s_1,s_2),\quad s_1s_2\ne0,\quad Cs_2=Ds_1
\]
with the displayed symmetry condition solvable exactly for $CD\ne0$. Take $W=N$. Then $\det k=(BE-CD)(D/C)s_1^2$.

\emph{If $f\ne0$}, $l_1=l_2=-1$, $B=E=0$. Without a graph,
\[
 u_1=-C/f,\quad v_2=D/f,\quad
 k=\begin{pmatrix}\Pi/f&0\\0&-f\end{pmatrix}\begin{pmatrix}0&r\\q_0&0\end{pmatrix}.
\]
Symmetry gives $r=-q_0 f^2/\Pi$ and $\det k=-q_0^2f^2<0$ for any $q_0\ne0$. These maps satisfy both mixed equations. With a graph, $B'=E'=0$ by \eqref{eq:affRRlcs}, hence $k=M'\diag(s_1,s_2)$ again has zero diagonal.
\end{proof}

These two theorems concern the individual LCS pair, not only its Lie algebra. They also exhibit explicit obstructions to lifting LCS structures on Lie algebras that do admit complex-product structures. For example, on $\operatorname{aff}(\mathbb C)$ take $q=f=1$, $M=0$, $\theta=-2\tau_1$: this is LCS with $\Pi=1$, but no compatible integrable Born lift exists.

\subsection{An explicit polynomial criterion for arbitrary fixed LCS pairs}
The matched-pair description is structural. The following equivalent formulation gives a decision procedure that does not require finding the subalgebras in advance. Write the structure constants of $\fg$ in a fixed basis as $[e_i,e_j]=\sum_k c_{ij}^k e_k$, and let $M=(\omega(e_i,e_j))$. Define $C(x,y)^k=\sum_{ij}c_{ij}^k x_i y_j$.
\begin{theorem}\label{thm:polynomial}
For a fixed LCS pair the existence of an integrable Born lift of signature $(2p,2q)$ is equivalent to feasibility over $\R$ of the finite polynomial system in two $2n\times2n$ matrices $P,J$ and a $2n\times2n$ matrix $T$:
\begin{align}
P^2=I,\qquad J^2=-I,\qquad PJ+JP&=0,\label{eq:algtest1}\\
P^tMP=-M,\qquad J^tMJ&=M,\label{eq:algtest2}\\
C(Ae_i,Ae_j)-A C(Ae_i,e_j)-A C(e_i,Ae_j)+\epsilon_A C(e_i,e_j)&=0,\label{eq:algtest3}\\
T^t(MJ)T=\operatorname{diag}(I_{2p},-I_{2q}).\label{eq:algtest4}
\end{align}
In \eqref{eq:algtest3}, take $A=P,J$, $\epsilon_P=1$, $\epsilon_J=-1$ and $i<j$. For rational or real-algebraic input coefficients the test is decidable by quantifier elimination over real closed fields \cite{BPR}. With symbolic real parameters it defines a semialgebraic set of parameter values admitting a lift, provided the LCS constraints are included.
\end{theorem}
\begin{proof}
For \eqref{eq:algtest1}--\eqref{eq:algtest2},
\[
 (MJ)^t=-J^tM=MJ,\quad \det(MJ)\ne0,\quad J\fg_+=\fg_-.
\]
Equation \eqref{eq:algtest3} is $N_A(e_i,e_j)=0$. Sylvester's law gives \eqref{eq:algtest4} iff $\sgn(MJ)=(2p,2q)$. Projecting the polynomial solution set to the input parameters gives the claim by real quantifier elimination \cite{BPR}.
\end{proof}
This criterion is finite and exact but not necessarily computationally cheap. It is a way to turn the four-dimensional LCS normal forms of \cite{ABP} into explicit polynomial problems, without inferring compatibility from separate existence of LCS and complex-product structures. It also distinguishes fixed LCS forms from the weaker classification of underlying Lie algebras.
\subsection{A small polynomial test in dimension four}\label{sec:chart}
The matrix test above is applicable in all dimensions. For the four-dimensional fixed-form problem one can reduce the number of unknowns by using the affine charts of $\operatorname{Gr}(2,4)$. The following description is independent of the chosen LCS normal form and can be implemented using only the structure constants and the matrix of $\omega$.
\begin{proposition}\label{prop:chart}
Let $M_0$ denote the matrix of the prescribed two-form on a four-dimensional Lie algebra. For each of the $\binom42^2=36$ choices of two ordered increasing pivot pairs $I,J_0\subset\{1,2,3,4\}$, choose $4\times2$ matrices $U,W$ whose rows with indices $I,J_0$, respectively, form the identity matrix. The other entries are free. Write $u_i,w_i$ for the columns, $E_0=[U\ W]$, $\delta=\det E_0$, $L=U^tM_0 W$, and let $A\in\operatorname{Mat}_{2\times2}(\R)$. For a vector $v$, let $v_I,v_{J_0}$ denote its two pivot coordinates. Then there is a compatible integrable Born lift if and only if in at least one chart the following system is feasible:
\begin{align*}
 \delta&\ne0,\quad \det A\ne0,\quad U^tM_0 U=W^tM_0 W=0,\\
 [u_1,u_2]&=U[u_1,u_2]_I,\quad [w_1,w_2]=W[w_1,w_2]_{J_0},\\
 LA&=(LA)^t.
\end{align*}
In addition, writing
\[
 h=[WAe_1,u_2]+[u_1,WAe_2],\qquad
 \binom{v_U}{v_W}=\operatorname{adj}(E_0)h,
\]
where $e_1,e_2$ are the standard vectors in $\R^2$, impose
\begin{align*}
 \delta[WAe_1,WAe_2]&=WA v_U,\\
 \delta A[u_1,u_2]_I&=v_W.
\end{align*}
For a positive lift further impose $(LA)_{11}>0$ and $\det(LA)>0$; for a neutral lift impose $\det(LA)<0$; for a negative definite lift impose $(LA)_{11}<0$ and $\det(LA)>0$.
\end{proposition}
\begin{proof}
Choose a nonzero minor of each frame and normalize it to $I_2$. Then
\[
 v\in\operatorname{im}U\iff v=Uv_I,\quad
 E_0^{-1}h=\delta^{-1}\binom{v_U}{v_W},\quad
 \pi_U h=Uv_U/\delta,\quad \pi_W h=Wv_W/\delta.
\]
Substitute in Theorem~\ref{thm:fixed} for $(u_1,u_2)$. Since $k=LA$ and $H\simeq k\oplus k$, the three signature tests follow from the principal minors.
\end{proof}
In each chart there are twelve scalar unknowns (four free entries in each plane matrix and four in $A$), and all tests are polynomial equalities or strict sign conditions. This gives a smaller exact input to real quantifier elimination than the unconstrained endomorphism test, and provides an independent way of checking examples in Section~\ref{sec:fixedheis}.

\subsection{Equivalence of structures}
For ordered matched-pair data, an isomorphism is exactly a simultaneous linear isomorphism $U:V\to V'$ preserving $k$, both brackets, both characters, and both actions. Indeed commutation with $P$ makes it block diagonal, commutation with $J$ identifies the blocks, and preservation of $\omega,\theta$ gives the metric and character identities. Preservation of the mixed brackets gives $Ub_xy=b'_{Ux}Uy$ and $Ua_xy=a'_{Ux}Uy$. Conversely these identities suffice. For fixed $(\fg,\omega,\theta)$ the actual moduli set is the quotient of the solution set of \eqref{eq:algtest1}--\eqref{eq:algtest3} of the specified signature by
\[
\operatorname{Aut}(\fg,\omega,\theta)=\{F\in\operatorname{Aut}(\fg):F^tMF=M,\ \theta\circ F=\theta\},
\]
acting by simultaneous conjugation. This quotient is not the same as a list of Lie algebra isomorphism types.

\section{Four-dimensional classification and prescribed forms}\label{sec:four}
We now give an exhaustive list at the level of underlying real Lie algebras. This differs from prescribing an individual LCS form: the latter has already been completely treated in the almost abelian, nilpotent, affine and non-solvable cases, and is more restrictive in general. We use the classification of four-dimensional solvable algebras carrying complex-product structures in Andrada, Barberis, Dotti and Ovando \cite[Table 4]{ABDO}.
\begin{theorem}\label{thm:four}
A real four-dimensional Lie algebra admits at least one integrable LCB structure with nonzero Lee form, of some allowed signature, if and only if it belongs to one of the following classes:
\begin{enumerate}
\item An almost abelian algebra $\R t\ltimes_D\R^3$ satisfying at least one of the following conditions:
\begin{enumerate}
\item $\operatorname{rank}D=1$;
\item $D$ is diagonalizable over $\R$ with eigenvalue list $(c,r,r)$ and $r\ne0$;
\item $D$ has a real eigenvalue $c$ with $\dim\ker(D-cI)\ge2$ and $\tr D-c\ne0$.
\end{enumerate}
\item $\operatorname{aff}(\R)\oplus\operatorname{aff}(\R)$ or $\operatorname{aff}(\mathbb C)$, the latter regarded as a real algebra.
\item A Heisenberg extension with basis $t,e,f,z$ and nonzero brackets among
\begin{equation}\label{eq:heisdiag}
[e,f]=z,\quad [t,e]=a e,\quad [t,f]=b f,\quad [t,z]=(a+b)z,
\end{equation}
where $(a,b)\ne(0,0)$; or the Jordan extension with brackets
\begin{equation}\label{eq:heisjordan}
[e,f]=z,\quad [t,e]=e,\quad [t,f]=e+f,\quad [t,z]=2z.
\end{equation}
\item $\R\oplus\mathfrak{sl}(2,\R)$.
\end{enumerate}
The list describes types up to Lie algebra isomorphism, allowing redundancy in the matrix parameters. In \eqref{eq:heisdiag} the diagonal derivation can be simultaneously rescaled by a nonzero scalar and its two horizontal eigenvalues exchanged; standard irredundant parameters are $\mathfrak d_4$ and $\mathfrak d_{4,\lambda}$, $\lambda\ge1/2$. The Jordan extension is $\mathfrak h_4$.
\end{theorem}
\begin{proof}
\emph{Necessity.} Theorem~\ref{thm:reductive4} settles the Levi case. For solvable $\fg$, apply \cite[Table 4]{ABDO} to $(P,J)$. Outside the almost abelian case the correspondence is
\[
\begin{array}{lll}
\toprule
\text{Type in \cite{ABDO}} & \text{Parameters here} & \text{Horizontal action or model}\\
\midrule
\operatorname{aff}(\R)^{\oplus2},\ \operatorname{aff}(\mathbb C)& A=\R\oplus\R,\ \mathbb C&A\ltimes A\\
\mathfrak d_4 &(1,-1)&\diag(1,-1)\\
\mathfrak d_{4,1/2}&(1/2,1/2)& I/2\\
\mathfrak d_{4,1}&(1,0)&\diag(1,0)\\
\mathfrak d_{4,\lambda},\ \lambda>1/2,\ \lambda\ne1 &(\lambda,1-\lambda)&\diag(\lambda,1-\lambda)\\
\mathfrak h_4 &\eqref{eq:heisjordan}&J_2(1)\\
\bottomrule
\end{array}
\]
Indeed $(e,f,z)\mapsto(f,e,-z)$ exchanges $a,b$, and $t\mapsto st$ rescales both. For $a+b\ne0$ take $s=(a+b)^{-1}$ and $\lambda=\max(sa,sb)$. For $a+b=0$ take $s=1/a$. The nonreal horizontal pair is excluded by \cite[Theorem 2.7]{ABDO}. In the almost abelian case, Theorem~\ref{thm:aa4} gives
\begin{align*}
 \theta|_\fa\ne0&\Rightarrow\rk D=1,\\
 \theta|_\fa=0&\Rightarrow\tr D-c=-\theta(t)\ne0,\quad
 \begin{cases}D\sim\diag(c,r,r),\ r\ne0,\\
 \text{or }\dim\ker(D-cI)\ge2.\end{cases}
\end{align*}
\emph{Almost abelian witnesses.} In (1b) take $Z$ to be the first coordinate line. In (1c) take any eigenline $Z$ for $c$. Choose $0\ne z\in Z$, an area form $\bar\sigma$ on $\fa/Z$, and $\alpha\in\fa^*$ with $\alpha(z)=1$. For $p:\fa\to\fa/Z$ set
\[
 \omega=\tau\wedge\alpha+p^*\bar\sigma,\quad
 \theta=-(\tr D-c)\tau,\quad
 \bar\sigma(\bar Du,v)+\bar\sigma(u,\bar Dv)=(\tr D-c)\bar\sigma(u,v).
\]
Here $\tau=t^*$ and forms on $\fa$ vanish on $t$. In (1a) take $Dz\notin\R z$ (a nonscalar map cannot preserve every line), $E=\ker D$ and
\[
 \omega(t,z)=1,\quad \omega(t,E)=\omega(z,E)=0,\quad
 \omega|_E=\text{area form},\quad \theta|_\fa=-\iota_{Dz}(\omega|_\fa),\quad \theta(t)=0 .
\]
Then $\theta(D\fa)=0$, $d\omega(t,z,v)=-\omega(Dz,v)=\theta(v)$ for $v\in E$. The remaining triples give zero. Apply Theorem~\ref{thm:aa4}.

\emph{Other witnesses.} For the affine rows of Table~\ref{tab:witness}, $q=f=0$,
\[
 (M,\theta)=\left(\begin{pmatrix}0&1\\1&0\end{pmatrix},-\tau_1-\tau_2\right),\quad
 (I,-2\tau_1),
\]
so Theorems~\ref{thm:affRRfixed} and \ref{thm:affCfixed} apply. For \eqref{eq:heisdiag} exchange $e,f$ if needed: $b(2a+b)=0$ and $a(2b+a)=0$ together force $a=b=0$. In both Heisenberg rows $[At,Ae]=0$ and
\[
\begin{array}{c|ccc}
 & [At,e]+[t,Ae]=A[t,e]&d\omega=\theta\wedge\omega&k\\ \hline
 \eqref{eq:heisdiag}&-bz+(a+b)z=az&-(2a+b)\tau\wedge\mu\wedge\alpha&I_2\\
 \eqref{eq:heisjordan}&-z+2z=z&-\tau\wedge\mu\wedge\nu&\left(\begin{smallmatrix}0&1\\1&0\end{smallmatrix}\right)
\end{array}
\]
The reductive row is Theorem~\ref{thm:reductive4} with $\Delta=1$.
\end{proof}
\begin{remark}
The almost abelian description in Theorem~\ref{thm:four} is invariant under replacing $D$ by a nonzero scalar multiple of a similar matrix. It may therefore be used directly in place of a longer list of named isomorphism classes. The theorem asserts existence of \emph{some} nonzero-Lee LCS form and a compatible integrable Born pair. Theorems~\ref{thm:affCfixed} and \ref{thm:affRRfixed} give the full fixed-form criteria on the two affine types. Theorem~\ref{thm:heisfixed} treats all prescribed forms on the Heisenberg extensions.
\end{remark}

\subsection{Explicit representatives for the existence classification}
The coframe dual to $(t,e,f,z)$ is $(\tau,\mu,\nu,\alpha)$. For the reductive row use Theorem~\ref{thm:reductive4}.
\begin{center}
\small
\begin{longtable}{@{}p{.22\linewidth}p{.34\linewidth}p{.35\linewidth}@{}}
\caption{Witnesses for the four-dimensional existence classification.}\label{tab:witness}\\
\toprule
Lie algebra & LCS pair $(\omega,\theta)$ & Polarizations and map $A=J|_U$\\\midrule
\endfirsthead
\toprule
Lie algebra & LCS pair $(\omega,\theta)$ & Polarizations and map $A=J|_U$\\\midrule
\endhead
\bottomrule\endfoot
$\operatorname{aff}(\R)^{\oplus2}$ & $\tau_1\wedge\xi_2+\tau_2\wedge\xi_1$, $-\tau_1-\tau_2$ & $U=\spn(t_1,t_2)$, $W=N$, $At_i=x_i$; neutral.\\[4pt]
$\operatorname{aff}(\mathbb C)$ & $\tau_1\wedge\xi_1+\tau_2\wedge\xi_2$, $-2\tau_1$ & $U=\spn(t_1,t_2)$, $W=N$, $At_i=x_i$; positive.\\[4pt]
Diagonal Heisenberg extension \eqref{eq:heisdiag} & $b^{-1}\tau\wedge\nu+\mu\wedge\alpha$, $-(2a+b)\tau$ & $U=\spn(t,e)$, $W=\spn(f,z)$, $At=bf$, $Ae=z$; positive.\\[4pt]
Jordan Heisenberg extension \eqref{eq:heisjordan} & $\tau\wedge\alpha+\mu\wedge\nu$, $-\tau$ & $U=\spn(t,e)$, $W=\spn(f,z)$, $At=f$, $Ae=z$; neutral.\\[4pt]
$\R\oplus\mathfrak{sl}(2,\R)$ & $d\alpha-\theta\wedge\alpha$, $\theta=t^*$, $\alpha(h)=1$, $\alpha(t)=\alpha(e)=\alpha(f)=0$ & $U=\spn(h-2t,e)$, $W=\spn(h+2t,f)$, $A(h-2t)=2f$, $Ae=-(h+2t)/2$; neutral.\\
\end{longtable}
\end{center}
In the diagonal row exchange $e,f$ if necessary so that $b(2a+b)\ne0$. The almost abelian witnesses are the normal forms and constructions in Theorems~\ref{thm:adapted} and \ref{thm:aa4}, together with the rank-one construction in Theorem~\ref{thm:four}. The two affine rows can be replaced by any admissible prescribed LCS form using Theorems~\ref{thm:affCfixed} and \ref{thm:affRRfixed}. The next subsection determines all the signatures on both Heisenberg families.

\subsection{Prescribed forms on the Heisenberg extensions}\label{sec:fixedheis}
We now determine the signature sets for the diagonal and Jordan extensions in item~(3) of Theorem~\ref{thm:four}. All tests use the original two-form. In a frame $(t,e,f,z)$ write
\[
 [e,f]=z,\quad [t,e]=ae,\quad [t,f]=\delta e+bf,\quad [t,z]=(a+b)z.
\]
Here $\delta=0$ in the diagonal case and $a=b=\delta=1$ in the Jordan case. Put
\[
 (m,n,c,d,k,j)=(\omega_{te},\omega_{tf},\omega_{tz},
 \omega_{ef},\omega_{ez},\omega_{fz}),\qquad
 \Pi=mj-nk+cd\ne0.
\]
Here $\Pi$ is the Pfaffian of $\omega$ in the ordered frame $(t,e,f,z)$. We write $\mathsf D=\{(4,0),(0,4)\}$ and $\mathsf N=\{(2,2)\}$. Interchanging the horizontal eigenvectors in the diagonal case replaces $(e,f,z)$ by $(f,e,-z)$ and hence
\[
 (a,b;m,n,c,d,k,j)\longmapsto (b,a;n,m,-c,-d,-j,-k).
\]
This change of frame preserves $\Pi$.

\begin{theorem}\label{thm:heisfixed}
Let $(\fg,\omega,\theta)$ be a four-dimensional Heisenberg extension in the above frame with a prescribed LCS pair and $\theta\ne0$. The set of signatures of integrable Born lifts is as follows.
\begin{enumerate}
\item If $\delta=0$ and $a\ne b$, take the union of the sets below for the two orders of the horizontal eigenvectors:
\[
 \mathcal S_{e,f}=
 \begin{cases}
 \mathsf D & b\ne0,\ k\ne0,\ -b\Pi>0,\\
 \mathsf N & b\ne0,\ k\ne0,\ -b\Pi<0,\\
 \mathsf N & b\ne0,\ k=j=m=0,\ c=bd,\\
 \varnothing & \text{otherwise}.
 \end{cases}
\]
\item If $\delta=0$ and $a=b\ne0$, the set is $\mathsf D\cup\mathsf N$.
\item If $a=b=\delta=1$, the set is $\mathsf N$ when $k=j=m=0$ and $c=d$, and is empty otherwise. Equivalently, a lift exists in this case if and only if $\theta=-t^*$ and $\omega(t,e)=0$.
\end{enumerate}
\end{theorem}

\begin{proof}
Put $N=\Span{e,f,z}$ and call the image in $N/\R z$ the horizontal projection. In the Jordan case $[\fg,\fg]=N$, so $\theta=\ell t^*$. Evaluating $d\omega=\theta\wedge\omega$ on $(t,e,f)$, $(t,e,z)$ and $(t,f,z)$ gives respectively
\[
 c=(2+\ell)d,\qquad (3+\ell)k=0,\qquad k+(3+\ell)j=0.
\]
In particular $k=0$ even when $\ell=-3$. If $k=j=0$ and $c=d$, then $\Pi=d^2\ne0$ forces $\ell=-1$. Conversely $\ell=-1$ implies $k=j=0$ and $c=d$. This proves the equivalence of the two coefficient tests in item~(3).

\smallskip\noindent\emph{Equations for a fixed pair of planes.}
Let $(u_1,u_2)=(X,Y)$ and $(w_1,w_2)=(T,V)$ be bases of complementary Lagrangian subalgebras $U,W$ such that
\[
 [X,Y]=\lambda Y,\quad [T,V]=\mu V,\qquad
 A=\begin{pmatrix}p&r\\q&s\end{pmatrix},\quad D_A=ps-qr\ne0.
\]
Here $AX=pT+qV$ and $AY=rT+sV$. Since $[AX,AY]=\mu D_A V$ and $A(-rX+pY)=D_A V$, the two projections in \eqref{eq:graph} combine into the linear identity
\begin{equation}\label{eq:linearplanes}
 p[T,Y]+q[V,Y]+r[X,T]+s[X,V]
 =\mu(-rX+pY)+\lambda(rT+sV).
\end{equation}
For $L_{ij}=\omega(u_i,w_j)$ the matrix of $H|_U$ is $LA$. Symmetry is equivalent to
\begin{equation}\label{eq:fixedsym}
 L_{11}r+L_{12}s=L_{21}p+L_{22}q .
\end{equation}
If $F$ has columns $(X,Y,T,V)$ in the original frame, the matrix of $\omega$ in this basis has off-diagonal blocks $L,-L^t$ and zero diagonal blocks. Its Pfaffian is $-\det L$. Thus
\begin{equation}\label{eq:pfsign}
 \det(LA)=-\Pi\,\det(F)\,D_A .
\end{equation}
A negative value gives the neutral signature. A positive value gives both definite signs by replacing $A$ with $-A$. Neither calculation changes the prescribed form.

Both planes cannot lie in $N$ by dimension. Exchanging them replaces $P$ by $-P$ and preserves $H$. If a plane meets $N$ in a line, take its first vector with $t$-coefficient one and its second vector on the line. Closure under the bracket means that the second vector is an eigenvector of the adjoint action of the first. Modulo $z$, this action is precisely the horizontal action of $t$.

\smallskip\noindent\emph{One plane inside the Heisenberg ideal.}
Every two-dimensional subalgebra in $N$ contains $z$, since independent horizontal projections bracket to a nonzero multiple of $z$. Exchange the planes if necessary. For $W\subset N$ the line $U\cap N$ projects to an eigenline, which we take to be $\R e$. After scaling and adding multiples of the second vector to the first we have
\[
 Y=e+yz,\quad X=t+byf+uz,\quad W=\Span{V=f+ve,z}.
\]
Indeed $[X,Y]=aY$ forces the coefficient $by$. Isotropy requires
\begin{equation}\label{eq:planesiso}
 m+(c-bd)y+bjy^2-uk=0,\qquad j+vk=0 .
\end{equation}
To avoid a change of basis in $W$, use $(V,z)$ in place of $(T,V)$ in \eqref{eq:linearplanes}. Thus $AX=pV+qz$, $AY=rV+sz$. Write $[X,V]=\delta'Y+bV+gz$, where $\delta'=\delta+(a-b)v$.
Since $[V,Y]=-z$ and $[X,z]=(a+b)z$, the mixed sum is
\[
 r\delta'Y+rbV+\bigl(-p+rg+(a+b)s\bigr)z=a(rV+sz).
\]
Consequently $r\delta'=0$, $(b-a)r=0$ and $p=rg+bs$. For distinct eigenvalues the second equation forces $r=0$ and for the Jordan block the first does, since $\delta'=1$. Hence $D_A=bs^2\ne0$. The frame $(X,Y,V,z)$ has determinant one, giving $\det(LA)=-b\Pi s^2$.

If $k\ne0$, choose $y=0$, $u=m/k$ and $v=-j/k$ in \eqref{eq:planesiso}. Then $s=1$, $p=b$, $r=0$ and $q=(L_{12}-bL_{21})/k$ satisfy \eqref{eq:fixedsym}, since $L_{22}=k$. This realizes the claimed signature for every $b\ne0$ in this case.

If $k=0$, isotropy gives $j=0$. Now $L_{12}=c$ and $L_{21}=d$, so symmetry gives $c=bd$. Equation~\eqref{eq:planesiso} then forces $m=0$. Conversely take $X=t$, $Y=e$, $V=f$, $AX=bf$ and $AY=z$. The metric matrix on $U$ is
$\left(\begin{smallmatrix}bn&bd\\bd&0\end{smallmatrix}\right)$, with determinant $-b^2d^2<0$ because $\Pi=bd^2\ne0$.

\smallskip\noindent\emph{Scalar horizontal action.}

For a scalar action rescale $t$ so that $a=b=1$. If the functional $\omega(\cdot,z)$ on $N$ is nonzero, choose $e,f$ with $k\ne0$, $j=0$ and redefine $z=[e,f]$. Set $v=0$ and solve for $u$ in \eqref{eq:planesiso}. Then $g=-y$ and
\[
 L=\begin{pmatrix}n&c\\d&k\end{pmatrix},\quad
 p=s-yr,\qquad kq=nr+cs-dp .
\]
For $r=0,s=1$ the determinant of $A$ is positive. For $r=1,s=0$ it is $-(n+dy)/k$. If $d\ne0$ choose $y$ to make it negative. If $d=0$, take $r=s=1$ and vary $y$ in $1-y-(n+c)/k$. When $k=j=0$, choose $e$ so that $m=0$. With $v=u=0$, $r=1$ the equations are
\[
 (c-d)y=0,\qquad n+dy=(d-c)s,\qquad p=s-y .
\]
Here $cd=\Pi\ne0$. If $c\ne d$, choose $y=0$ and $s=n/(d-c)$. If $c=d$, choose $y=-n/d$ and $s=0$. In either case $D_A=ps-q$ takes both signs as $q$ varies. This proves item~(2), so we can now restrict to distinct eigenvalues and the Jordan block.

\smallskip\noindent\emph{Neither plane lies in $N$.}
Normalize their first vectors $X,T$ to have $t$-coefficient one. Their second vectors $Y,V$ span independent lines in $N$. Each horizontal projection is zero or an eigenvector.

If one line is central, take $Y=z$, and let $V$ project to an eigenvector of eigenvalue $b$. Then $[X,Y]=(a+b)Y$, $[T,V]=bV$. Modulo $\Span{Y,V}$ the vector $[X,T]$ equals $a(T-X)$, since $T-X$ projects to the quotient horizontal line. Comparing the $X,T$ coefficients in \eqref{eq:linearplanes} gives $(a-b)r=ar=0$, hence $r=0$. Write $[X,V]=bV+\gamma z$. Comparison of $V,z$ gives $as=0$ and $ap+\gamma s=0$. Here $\gamma z=[X-T,V]\ne0$, contradicting $s\ne0$.

If the horizontal lines are independent, only the distinct diagonal case needs consideration. Write $Y=e+y z$, $V=f+v z$ and $T-X=\alpha Y+\beta V+\gamma z$, with $\gamma\ne0$. The $t$-component of \eqref{eq:linearplanes} gives $(a-b)r=0$, hence $r=0$. Reducing modulo $z$ now gives $(a-b)p=(b-a)s=0$.
Thus $p=r=s=0$, which is impossible.

Finally suppose the two nonzero horizontal projections span the same line. Use its eigenvector $e$, and write $Y=e+yz$ and $V=Y+hz$ with $h\ne0$. Retaining $h$ avoids rescaling the original frame. Subtract multiples of $Y,V$ from $X,T$ respectively to remove their $e$-components. The equations $[X,Y]=aY$ and $[T,V]=aV$ give
\[
 X=t+byf+uz,\quad T=X+bhf+wz,\qquad \det F=bh^2\ne0.
\]
In particular $b\ne0$. The mixed brackets are
\begin{align*}
 [T,Y]&=aY-bhz,& [X,V]&=aY+(a+b)hz,\\
 [X,T]&=b(T-X)+bh\delta Y+(aw-bh\delta y)z,& [V,Y]&=0.
\end{align*}
Subtract the right side of \eqref{eq:linearplanes} with $\lambda=\mu=a$ and compare the independent vectors $T-X,Y,z$. The terms $asY$ cancel, leaving
\begin{equation}\label{eq:parallel}
 (b-a)r=0,\qquad bh\delta r=0,\qquad
 bh(s-p)+r(aw-bh\delta y)=0 .
\end{equation}
Either $a\ne b$ or $\delta\ne0$, so $r=0$ and $p=s\ne0$. If $k\ne0$, equation~\eqref{eq:pfsign} gives $-b\Pi h^2s^2$, of the same sign as in the first construction.

If $k=0$, isotropy gives $Q(y)=Q(y+h)=0$ for
\[
 Q(\xi)=m+(c-bd)\xi+bj\xi^2 .
\]
Indeed the coefficients of $z$ in $X$ and $T$ have no effect when $k=0$. Since $L_{22}=0$, symmetry gives $L_{12}=L_{21}$. But
\[
 L_{12}=h\omega(X,z)=h(c+byj),\qquad
 L_{21}=\omega(Y,T-X)=bh(d-yj).
\]
Thus $0=L_{12}-L_{21}=hQ'(y)$. The identity
$Q(y+h)-Q(y)-hQ'(y)=bjh^2$ implies $j=0$. It follows that $c=bd$ and $m=0$, with $\det(LA)=-b^2h^2d^2s^2<0$. These conditions have already been realized with one plane in $N$. The three possible relative positions of the horizontal projections exhaust the case in which neither plane lies in $N$.

\end{proof}

\begin{example}
For $a=1$, $b=2$ and $\delta=0$, take $\theta=-4\tau$ and
$\omega_\epsilon=(\epsilon/2)\tau\wedge\nu+\mu\wedge\alpha$ with $\epsilon=\pm1$ in the coframe of Table~\ref{tab:witness}. Both forms have differential $-4\tau\wedge\mu\wedge\alpha$. Here $k=1$, $j=0$ and $-b\Pi=\epsilon$. The reversed order contributes nothing. With $U=\Span{t,e}$, $W=\Span{f,z}$, $At=2f$ and $Ae=z$ we get $H|_U=\diag(\epsilon,1)$. Changing the sign of one coefficient therefore exchanges the definite and neutral alternatives on the same Lie algebra with the same Lee form.
\end{example}

\begin{example}
On the Jordan extension take $\theta=-\tau$ and $\omega=\tau\wedge\alpha+\mu\wedge\nu$ as in Table~\ref{tab:witness}. A second realization uses
\[
 X=t,\quad Y=e,\quad T=t+f,\quad V=e+z,\quad AX=T+qV,\quad AY=V.
\]
Here $L=\left(\begin{smallmatrix}0&1\\1&0\end{smallmatrix}\right)$, so $\det(LA)=-1$ for all $q$. On the same algebra take $\theta=-4\tau$ and $\omega=-2\tau\wedge\alpha+\mu\wedge\nu$. Indeed $d\alpha=-2\tau\wedge\alpha-\mu\wedge\nu$ and $d(\mu\wedge\nu)=-2\tau\wedge\mu\wedge\nu$ give $d\omega=\theta\wedge\omega$. Now $c=-2\ne d=1$, so there is no lift.
\end{example}

\begin{example}
For the scalar action $a=b=1$ and $\delta=0$, the pair $\theta=-\tau$, $\omega=\tau\wedge\alpha+\mu\wedge\nu$ admits $U=\Span{t,e}$ and $W=\Span{f,z}$ with $At=z$, $Ae=\epsilon f$, $\epsilon=\pm1$. The two mixed terms give $[At,e]+[t,Ae]=\epsilon f=A[t,e]$. The metric on $U$ is $\diag(1,\epsilon)$, exhibiting both signature types on the same ordered splitting.
\end{example}

\section{Canonical conformal connection and rigidity}\label{sec:conn}
The Lee form prescribes how the three tensors change under parallel transport. We use the Weyl product to construct a connection with this weight, then compare generalized torsion, ordinary torsion and curvature.

For a nondegenerate symmetric form $h$ on a Lie algebra the Levi--Civita product is determined by
\begin{equation}\label{eq:koszul}
2h(\nabla^h_XY,Z)=h([X,Y],Z)-h([Y,Z],X)+h([Z,X],Y).
\end{equation}
Define the torsion-free Weyl product for a one-form $\theta$ by
\begin{equation}\label{eq:weyl}
W^h_XY=\nabla^h_XY-\tfrac12\{\theta(X)Y+\theta(Y)X-h(X,Y)\theta^{\sharp_h}\}.
\end{equation}
Then $W^h h=\theta\otimes h$ by direct substitution. This property and zero torsion characterize it uniquely, for every nondegenerate signature: the difference of two such products is symmetric in the first two arguments and, after metric contraction, skew in the last two, hence zero. For an algebraic Born structure define $C_XY=\sum_{\epsilon=\pm}\pi_\epsilon W^\eta_X(\pi_\epsilon Y)$. Since $\eta$ pairs the opposite eigenspaces and vanishes on each eigenspace, $C\eta=\theta\otimes\eta$ and $CP=0$.

We use the following conformal version of the Born generalized torsion, in the invariant setting:
\begin{align}
\eta([\![ X,Y]\!]_\theta,Z)&=\eta(C_XY-C_YX,Z)+\eta(C_ZX,Y),\label{eq:dbracket}\\
\mathcal T^D_\theta(X,Y,Z)&=\eta(D_XY-D_YX,Z)+\eta(D_ZX,Y)-\eta([\![ X,Y]\!]_\theta,Z).\label{eq:gtors}
\end{align}
For $D\eta=\theta\otimes\eta$, put $A=D-C$. Then
\[
 \eta(A_XY,Z)=-\eta(Y,A_XZ),\qquad
 \mathcal T^D_\theta(X,Y,Z)=\cyc\eta(A_XY,Z).
\]
At $\theta=0$, $C=\sum_\epsilon\pi_\epsilon\nabla^\eta\pi_\epsilon$ and \eqref{eq:gtors} gives the contracted generalized torsion of \cite[equation (2.32)]{FRS} for the canonical bracket. If $d\theta=0$, choose $df=\theta$ locally on the group. For $h_0=e^{-f}h$, $h=\eta,H$,
\[
 W^h=\nabla^{h_0},\qquad C=C^{\eta_0}_0,\quad
 [[X,Y]]_\theta=[[X,Y]]^{\eta_0}_0,\qquad
 \mathcal T^{D,\eta_0}_0=e^{-f}\mathcal T^{D,\eta}_\theta .
\]
The algebraic construction also applies for $d\theta\ne0$.
\begin{theorem}\label{thm:connection}
For any algebraic Born structure and any invariant one-form $\theta$, there is a unique bilinear product $\mathcal B$ satisfying
\[
\mathcal B\eta=\theta\otimes\eta,\quad \mathcal B H=\theta\otimes H,\quad
\mathcal B\omega=\theta\otimes\omega,\quad \mathcal T^{\mathcal B}_\theta=0.
\]
For $X,Y\in\fg_\epsilon$ and $Z\in\fg_{-\epsilon}$ it is given by
\begin{equation}\label{eq:bornconn}
\mathcal B_XY=\pi_\epsilon W^H_XY,\qquad
\mathcal B_XZ=-J\pi_\epsilon W^H_X(JZ).
\end{equation}
No closedness assumption on $\theta$ or $\omega$ is needed for this algebraic result.
\end{theorem}
\begin{proof}
For $X,Y,Y'\in\fg_\epsilon$, $Z\in\fg_{-\epsilon}$, \eqref{eq:bornconn} gives
\begin{align*}
 [\B_X,P]&=[\B_X,J]=0,\\
 H(\B_XY,Y')+H(Y,\B_XY')&=-\theta(X)H(Y,Y'),\\
 \B_XY-\B_YX&=\pi_\epsilon[X,Y]=C_XY-C_YX.
\end{align*}
The second identity transports by $J$ to the other block. Since $\omega=-H(\cdot,J\cdot)$, $\eta=\omega(\cdot,P\cdot)$, all three weights coincide. Isotropy gives $\eta((\B-C)_ZX,Y)=0$, so alternation gives $\mathcal T_\theta^{\B}=0$.

Conversely $D\eta=\theta\otimes\eta$, $D\omega=\theta\otimes\omega$, $DH=\theta\otimes H$ imply $DP=DJ=0$ by differentiating $P=\omega^{-1}\eta$, $J=\omega^{-1}H$. Hence
\[
 (D-C)_ZX\in\fg_\epsilon\Rightarrow\eta((D-C)_ZX,Y)=0,\qquad
 0=\mathcal T_\theta^D(X,Y,Z)=\eta(D_XY-D_YX-\pi_\epsilon[X,Y],Z).
\]
The pairing $\fg_\epsilon\times\fg_{-\epsilon}$ is perfect. Thus $F(X,Y,Y')=H((D-\B)_XY,Y')$ on $\fg_\epsilon$ satisfies
\[
 F_{ijk}=F_{jik}=-F_{jki}=-F_{kji}=F_{kij}=F_{ikj}=-F_{ijk}.
\]
Nondegeneracy gives $D_XY=\B_XY$ and $D_XZ=-JD_X(JZ)=\B_XZ$.
\end{proof}
\begin{corollary}\label{cor:ordtorsion}
For same-sign vectors $X,Y\in\fg_\epsilon$ the ordinary torsion is $T(X,Y)=-\pi_{-\epsilon}[X,Y]=-N_P(X,Y)/4$. For $X\in\fg_+$ and $Z\in\fg_-$,
\[
T(X,Z)=-J\pi_+W^H_X(JZ)+J\pi_-W^H_Z(JX)-[X,Z].
\]
If the structure is integrable, the same-sign restriction of $\mathcal B$ is the Weyl product of its metric Lie subalgebra with restricted Lee character.
\end{corollary}
\begin{proof}
$T(X,Y)=\pi_\epsilon[X,Y]-[X,Y]$, while
$T(X,Z)=\B_XZ-\B_ZX-[X,Z]$ gives the mixed formula by \eqref{eq:bornconn}. For $N_P=0$, $T|_{\fg_\epsilon}=0$, $\B H_\epsilon=\theta|_{\fg_\epsilon}\otimes H_\epsilon$ along the factor, so \eqref{eq:weyl} applies.
\end{proof}
\begin{proposition}
For every algebraic Born structure the curvature is
\[
R^{\mathcal B}(X,Y)=[\mathcal B_X,\mathcal B_Y]-\mathcal B_{[X,Y]}
=K(X,Y)-\tfrac12 d\theta(X,Y)\Id,
\]
where $K$ is $H$-skew and commutes with $P,J$. In particular $\tr R^{\mathcal B}=-n d\theta$, and for LCS data the curvature lies in the diagonal copy of $\mathfrak{so}(p,q)$.
\end{proposition}
\begin{proof}
Put $R=R^{\B}(X,Y)$. From $\B P=\B J=0$ and $\B H=\theta\otimes H$,
\[
 [R,P]=[R,J]=0,\quad -H(Ru,v)-H(u,Rv)=d\theta(X,Y)H(u,v).
\]
Thus $K=R+\tfrac12 d\theta(X,Y)\Id$ is skew, and $\tr R=-\tfrac12(2n)d\theta(X,Y)$.
\end{proof}
\subsection{Comparison with the complex-product connection}
\begin{proposition}\label{prop:obata}
For integrable $P,J$ there is a unique torsion-free product $O$ preserving $P,J$. Its restrictions to the two polarizations are the affine products $b,a$ of Theorem~\ref{thm:affine}. For $X\in\fg_+$ and $Y\in\fg_-$,
\[
O_XY=\pi_-[X,Y],\qquad O_YX=-\pi_+[X,Y],
\]
and commutation with $J$ determines its other blocks. Put $S_X(Y,Z)=(O_XH)(Y,Z)-\theta(X)H(Y,Z)$, and define $F$ by
\[
2H(F_XY,Z)=S_X(Y,Z)+S_Y(X,Z)-S_Z(X,Y).
\]
Then $W^H-O=F$ and for $X,Y\in\fg_\epsilon$, $Z\in\fg_{-\epsilon}$,
\[
(\mathcal B-O)_XY=\pi_\epsilon F_XY,\qquad (\mathcal B-O)_XZ=-J\pi_\epsilon F_X(JZ).
\]
In particular $T^{\mathcal B}=0$ if and only if $S=0$.
\end{proposition}
\begin{proof}
For $X\in\fg_+$, $Y\in\fg_-$, $T^O=OP=OJ=0$ forces
\[
 O_XY=\pi_-[X,Y],\quad O_YX=-\pi_+[X,Y],\quad
 O_{(x,u)}=\diag(b_x+a_u,b_x+a_u).
\]
Conversely \eqref{eq:torsionfree} gives $T^O=0$ as in \cite{AS}. Put $F=W^H-O$. Then
\[
 F_XY=F_YX,\qquad S_X(Y,Z)=H(F_XY,Z)+H(F_XZ,Y).
\]
Adding the $(X,Y,Z),(Y,X,Z)$ identities and subtracting $(Z,X,Y)$ gives $2H(F_XY,Z)$. Apply \eqref{eq:bornconn}. Finally
$S=0\iff O=W^H\Rightarrow\B=O\Rightarrow T^{\B}=0\Rightarrow\B=O\Rightarrow S=0$.
\end{proof}
\begin{theorem}\label{thm:rigid}
On an LCS Born Lie algebra of any allowed signature the following are equivalent: $T^{\mathcal B}=0$; the Weyl product $W^H$ preserves $P,J$; the structure is integrable and its complex-product connection satisfies $OH=\theta\otimes H$. In this case $R^{\mathcal B}=0$.
\end{theorem}
\begin{proof}
By Weyl uniqueness, \eqref{eq:bornconn} and Proposition~\ref{prop:obata},
\[
 T^\B=0\Rightarrow\B=W^H\Rightarrow W^HP=W^HJ=0
 \Rightarrow N_P=N_J=0,\quad O=W^H\Rightarrow OH=\theta\otimes H .
\]
Conversely $OH=\theta\otimes H\Rightarrow O=W^H=\B$. Locally $df=\theta$, $H_0=e^{-f}H$, $\B=\nabla^{H_0}$. Put $R_{XYZV}=H_0(R(X,Y)Z,V)$. For opposite signs $Z_+,V_-$,
\[
 [R(X,Y),P]=0\Rightarrow R_{XYZ_+V_-}=0
 \Rightarrow R_{Z_+V_-XY}=0\Rightarrow R(Z_+,V_-)=0.
\]
For $X,Y\in\fg_\epsilon$, $Z\in\fg_{-\epsilon}$, Bianchi and $\B J=0$ give
\[
 R(X,Y)Z=-R(Y,Z)X-R(Z,X)Y=0,\qquad R(X,Y)JZ=JR(X,Y)Z=0 .
\]
Since $J\fg_{-\epsilon}=\fg_\epsilon$, $R=0$.
\end{proof}
\subsection{Flatness and torsion in matched-pair coordinates}
\begin{theorem}\label{thm:flatcriterion}
Let the integrable LCB algebra be given by Theorem~\ref{thm:mp}. Denote by $G_x^+$ and $G_u^-$ the Weyl endomorphisms of the metric Lie algebras $(V_+,k,\lambda)$ and $(V_-,k,\mu)$ respectively, with both copies identified with $V$. For $(x,u)\in V\oplus V$ put $G_{(x,u)}=G_x^++G_u^-$. Then $\mathcal B_{(x,u)}$ is the diagonal action of $G_{(x,u)}$ on the two copies. In particular $\mathcal B$ is flat if and only if
\begin{align}
 [G_x^+,G_y^+]&=G_{[x,y]_+}^+, & [G_u^-,G_v^-]&=G_{[u,v]_-}^-,\\
 [G_x^+,G_u^-]&=-G_{a_ux}^++G_{b_xu}^- .\label{eq:crossflat}
\end{align}
Its ordinary torsion vanishes on each pure polarization and has mixed value
\begin{equation}\label{eq:torcriterion}
 T^{\mathcal B}((x,0),(0,u))=(a_ux-G_u^-x,\ G_x^+u-b_xu).
\end{equation}
Thus the flat structures with nonzero ordinary torsion are exactly the solutions of the flatness equations for which at least one of $G^+=b$, $G^-=a$ fails.
\end{theorem}
\begin{proof}
Corollary~\ref{cor:ordtorsion} and $\B J=0$ give $\B_X=\diag(G_X,G_X)$. For $X=(x,u)$, $Y=(y,v)$,
\[
 R^\B(X,Y)=\diag(K,K),\quad K=[G_X,G_Y]-G_{[X,Y]},\quad
 T^\B(X,Y)=(G_Xy-G_Yx,G_Xv-G_Yu)-[X,Y].
\]
Insert \eqref{eq:bracket} on $V_+^2$, $V_-^2$ and $V_+\times V_-$ to obtain \eqref{eq:crossflat}--\eqref{eq:torcriterion}.
\end{proof}
\begin{corollary}\label{cor:flat4}
Suppose $\dim\fg=4$. Fix a nonzero generator $S$ of the one-dimensional Lie algebra $\mathfrak{so}(V,k)$, whether $k$ is definite or neutral. There is a unique real linear functional $\chi$ on $\fg$ such that
\[
G_X=-\tfrac12\theta(X)\Id+\chi(X)S.
\]
The canonical connection is flat if and only if $\chi([\fg,\fg])=0$. When it is flat, it has nonzero ordinary torsion exactly when \eqref{eq:torcriterion} is nonzero for some $x,u$.
\end{corollary}
\begin{proof}
$G_X+G_X^*=-\theta(X)I$ and $\mathfrak{so}(V,k)=\R S$ imply
\[
 [G_X,G_Y]=0,\qquad -G_{[X,Y]}=-\chi([X,Y])S
\]
since $\theta([X,Y])=0$. Apply Theorem~\ref{thm:flatcriterion}.
\end{proof}

\subsection{Explicit canonical connections}
\begin{proposition}\label{prop:curvheis}
For the positive lift of \eqref{eq:heis}, define $A_i$ on $U=\spn(t,e_1,\ldots,e_m)$ ($m=n-1$) by $A_it=-e_i/2$, $A_ie_j=\delta_{ij}t/2$, and extend diagonally to $W$ by $J$-transport, denoting the extension by $\widehat A_i$. Then
\[
\mathcal B_t=-\tfrac12\Id,\quad \mathcal B_{e_i}=\widehat A_i,\quad \mathcal B_z=\mathcal B_{f_i}=0.
\]
The nonzero ordinary torsion entries up to antisymmetry are among
\[
T(t,z)=-z/2,\quad T(t,f_i)=-f_i/2,\quad T(e_i,z)=f_i/2,\quad T(e_i,f_j)=\delta_{ij}z/2.
\]
The only potentially nonzero curvature operators are $R(e_i,e_j)$, with $R(e_i,e_j)t=0$ and
\[
R(e_i,e_j)e_k=\tfrac14(\delta_{ik}e_j-\delta_{jk}e_i),
\]
and $J$-transport to $W$. The canonical connection is flat exactly in dimension four, has nonzero torsion in every dimension and is geodesically incomplete.
\end{proposition}
\begin{proof}
For the two abelian factors, \eqref{eq:weyl} gives
\[
 G_x^+y=-\tfrac12(\tau(x)y+\tau(y)x-k(x,y)t),\quad G^-=0,\quad
 \B_{[\fg,\fg]}=0.
\]
Thus $\B_{e_i}z=f_i/2$, $\B_{e_i}f_j=-\delta_{ij}z/2$. Subtracting $[e_i,f_j]=-\delta_{ij}z$ yields the stated torsion. Moreover
\[
 A_iA_jt=-\delta_{ij}t/4,\quad A_iA_je_k=-\delta_{jk}e_i/4,\qquad
 R^\B(e_i,e_j)|_U=[A_i,A_j].
\]
For left velocity $u(s)=a(s)t$,
\[
 u'+\B_u u=0\iff a'=a^2/2\iff a(s)=\frac{2a(0)}{2-sa(0)}.
\]
For $a(0)>0$ the velocity diverges at $2/a(0)$ also in the descended invariant frame on any compact quotient.
\end{proof}
\begin{proposition}\label{prop:curvaa}
For the data of Theorem~\ref{thm:adapted}, write $B=S-\ell\Id/2$, $S^*=-S$. The connection is zero in all directions of $\fa$; on $U$,
\[
\mathcal B_t t=-\ell t/2,\qquad \mathcal B_t x=(S-\ell\Id/2)x\quad(x\in E_+),
\]
and its other block is the $J$-transport. The connection is flat; its ordinary torsion vanishes exactly when $c=-\ell/2$.
\end{proposition}
\begin{proof}
On the positive polarization with metric $H(t,t)=\epsilon$ and $H|_{E_+}=k$, the Koszul formula gives
\[
\nabla_t t=0,\quad \nabla_t x=Sx,\quad \nabla_x t=\ell x/2,\quad
\nabla_x y=-\ell k(x,y)t/(2\epsilon).
\]
With $\theta^\sharp=(\ell/\epsilon)t$, \eqref{eq:weyl} gives $G_x^+=0$ for $x\in E_+$, $G_t^+t=-\ell t/2$, $G_t^+x=Bx$. Since $[W,W]=0$ and $\theta|_W=0$, $G^-=0$. Therefore
\[
 \B_{\fa}=0,\quad [\fg,\fg]\subset\fa\Rightarrow R^\B=0,\qquad
 T^\B(t,z)=(-\ell/2-c)z,\quad T^\B(t,E_+\oplus E_-)=T^\B(\fa,\fa)=0 .
\]
\end{proof}
\begin{corollary}
Within the nonzero-Lee adapted almost abelian class, ordinary torsion-freeness and unimodularity cannot hold simultaneously, since they require $c=-\ell/2$ and $c=(n-1)\ell$, respectively.
\end{corollary}

\section{Conclusion}
For a fixed LCS pair the two obstructions of Theorem~\ref{thm:lift} control a prescribed ideal polarization. Proposition~\ref{prop:comparison} identifies exactly what ordinary extension cohomology forgets. The exact sequence in Theorem~\ref{thm:sequence} expresses this loss in scalar twisted cohomology. In dimension four the prescribed nonzero-Lee problem is decided by Theorems~\ref{thm:aa4}, \ref{thm:reductive4}, \ref{thm:affCfixed}, \ref{thm:affRRfixed} and~\ref{thm:heisfixed}, together with the exclusion of the other underlying types in Theorem~\ref{thm:four}. In dimension six the nilpotent reduction yields two types and singles out one with only indefinite lifts.

Further questions concern the degenerate restriction $\omega|_{\fa\cap J\fa}$ in higher dimensions and the full automorphism orbits beyond Corollary~\ref{cor:orbits}. The marked quotient in Corollary~\ref{cor:marked} offers a starting point for understanding how automorphisms that move the ideal identify distinct polarizations.

\end{document}